\documentclass[11pt,a4paper]{article}
\usepackage[margin=23mm]{geometry}
\usepackage[T1]{fontenc}
\usepackage{lmodern}
\usepackage{microtype}
\usepackage{authblk}
\usepackage[numbers,sort&compress]{natbib}

\usepackage[section]{placeins}
\usepackage{graphicx, xcolor, psfrag, soul}
\usepackage{amssymb, amsmath, amsthm}
\usepackage{mathtools}
\usepackage{algorithm2e}
\usepackage[english]{babel}
\usepackage[utf8]{inputenc}
\usepackage{multirow}
\usepackage{siunitx}
\usepackage{array}
\usepackage{listings}
\usepackage{float}
\usepackage{color}
\usepackage{appendix}
\usepackage{subcaption}
\usepackage[bookmarks=true, hidelinks]{hyperref}
\definecolor{codegreen}{rgb}{0,0.6,0}
\definecolor{codegray}{rgb}{0.5,0.5,0.5}
\definecolor{codepurple}{rgb}{0.58,0,0.82}
\definecolor{backcolour}{rgb}{0.95,0.95,0.92}

\lstdefinestyle{mystyle}{
	backgroundcolor=\color{backcolour},
	commentstyle=\color{codegreen},
	keywordstyle=\color{magenta},
	numberstyle=\tiny\color{codegray},
	stringstyle=\color{codepurple},
	basicstyle=\ttfamily\footnotesize,
	breakatwhitespace=false,
	breaklines=true,
	captionpos=b,
	keepspaces=true,
	numbers=left,
	numbersep=5pt,
	showspaces=false,
	showstringspaces=false,
	showtabs=false,
	tabsize=2
}

\usepackage{booktabs}
\usepackage{import}
\usepackage{tablefootnote}
\newtheorem{remark}{Remark}
\newtheorem{proposition}{Proposition}
\newcommand{\rev}[1]{#1}
\newcommand{\lifex}{\texttt{life\textsuperscript{x}}}
\colorlet{pzgreen}{black}\DeclareRobustCommand{\pz}[1]{\textcolor{pzgreen}{#1}}
\newenvironment{revision}{}{}
\colorlet{red}{black}
\colorlet{blue}{black}

\everymath{\displaystyle}

\begin{document}
\title{\bfseries A Matrix-Free Fixed-Stress Solver for Large-Scale Linear Biot Poromechanics}
\author[1]{Junxiang Wang\thanks{Corresponding author. \href{mailto:junxiang.wang@polimi.it}{junxiang.wang@polimi.it}}}
\author[1,3]{Michele Bucelli}
\author[1]{Luca Formaggia}
\author[1]{Paolo Zunino}
\author[1,2]{Alfio Quarteroni}
\author[1]{Luca Dedè}
\affil[1]{MOX, Department of Mathematics, Politecnico di Milano, Piazza Leonardo da Vinci 32, 20133 Milan, Italy}
\affil[2]{Institute of Mathematics, École Polytechnique Fédérale de Lausanne (EPFL), Station 8, CH-1015 Lausanne, Switzerland}
\affil[3]{Oden Institute for Computational Engineering and Sciences, The University of Texas at Austin, Austin, TX 78712, USA}
\renewcommand\Affilfont{\small}
\setlength{\affilsep}{0.5em}
\date{}

\maketitle

\begin{abstract}
		\textcolor{red}{We present a fully matrix-free finite element implementation of an iterated fixed-stress splitting scheme for the quasi-static linear Biot poroelasticity problem. The displacement, pressure, and coupling operators are evaluated without assembling sparse matrices, using sum-factorized and vectorized cell kernels. The resulting mechanics and flow subproblems are solved by GMRES with matrix-free Chebyshev--Jacobi preconditioning. The solver is implemented in \lifex{} using the matrix-free infrastructure of \texttt{deal.II} and verified against manufactured solutions and the Mandel consolidation benchmark. We assess its computational performance through profiling and parallel scaling tests, and compare it with an} \textcolor{blue}{assembled} \textcolor{red}{configuration using algebraic multigrid. In a single-core benchmark with approximately 389,000 degrees of freedom and one fixed-stress sweep per time step, the matrix-free configuration is $8.2$ times faster and generates one sixteenth of the memory traffic of the} \textcolor{blue}{assembled configuration, with a $7.8$ times higher arithmetic intensity.} \textcolor{red}{This speedup reflects both matrix-free operator evaluation and the different preconditioners employed. For a problem with approximately 53 million degrees of freedom, strong scaling from 96 to 1,152 cores yields a parallel efficiency of $103\%$. In weak-scaling tests, the efficiency decreases to $30.8\%$ at 768 cores} \textcolor{blue}{while} \textcolor{red}{the mechanics iteration count increases under mesh refinement. These results demonstrate the potential of a fully matrix-free approach for large-scale poromechanics while highlighting the need for mesh-independent preconditioning to improve weak scalability.}
	\end{abstract}

\begin{center}
\begin{minipage}{0.9\textwidth}
\end{minipage}
\end{center}

\section{Introduction} \label{intro}
\textcolor{blue}{We consider the quasi-static coupling of porous-media flow and solid deformation described by the linear Biot model~\cite{biot1941general}. In poromechanics, deformation alters pore pressure and fluid transport, while the fluid pressure in turn influences the mechanical response, so the two fields are strongly coupled. Such models arise in cardiac perfusion, where they support the study of myocardial physiology and patient-specific cardiac digital twins~\cite{viola2023gpu,quarteroni2017integrated,quarteroni2019mathematical,niederer2019computational,regazzoni2022cardiac,bucelli2023mathematical,trayanova2011cardiac,peirlinck2021precision,chapelle2010poroelastic,cookson2012novel,barnafi2021mathematical,barnafi2022multiscale,di2021computational,zingaro2023comprehensive,wang2025efficient,richardson2021poroelastic,chabiniok2022dimensional,montino2024modeling,miller2025homogenised,westerhof2006cross}, in geotechnical engineering~\cite{wang2024modelling}, and in other biomechanical applications~\cite{cowin1999bone}. The linear model allows the solver to be verified against reference solutions and its cost to be measured; since nonlinear formulations lead to linearized or split subproblems of similar structure~\cite{both2022iterative,kraus2024fixed}, it also provides a baseline for cardiac models with anisotropic constitutive laws~\cite{holzapfel2009constitutive}.}

\textcolor{blue}{In three dimensions, resolving this coupling on fine meshes can lead to finite element systems with tens or hundreds of millions of degrees of freedom.} \textcolor{blue}{At this scale, global sparse matrices require substantial memory, and iterative solvers that repeatedly read them are often limited by memory bandwidth rather than floating-point performance.} Matrix-free finite element methods address this limitation by evaluating operators directly, \textcolor{blue}{which reduces memory traffic and increases arithmetic intensity} \cite{kronbichler2018performance}. Although matrix-free methods are well established for a range of single-field problems, extending them to coupled poromechanics \textcolor{blue}{is not trivial: it requires} coupling strategies and scalable preconditioners that operate entirely through matrix-free operator actions.

Several numerical strategies have been developed \textcolor{blue}{to handle the coupling in} Biot-type poromechanical systems. \textcolor{blue}{Monolithic formulations solve the displacement and pressure unknowns simultaneously, typically with block preconditioners, Schur-complement approximations, or algebraic multigrid~\cite{white2008stabilized,adler2017robust,lee2017parameter,white2011block,castelletto2016scalable,frigo2021efficient}. These solvers are robust, but assembling and storing the block operators can incur substantial memory costs. Partitioned schemes instead decouple the mechanics and flow subproblems.} Among them, fixed-stress splitting \textcolor{blue}{is} one of the most widely adopted iterative coupling strategies owing to its stabilization of the flow equation and its \textcolor{red}{favorable convergence properties} over a broad range of material parameters \cite{kim2011stability,kim2011stability2,storvik2019optimization,mikelic2013convergence,yoon2018spatial,kim2025neumann,castelletto2015accuracy,white2016block}. \textcolor{blue}{In each fixed-stress sweep, the contribution from the other field enters through the right-hand side of each subproblem, so the flow and mechanics operators can be applied separately.}

Matrix-free finite element methods have demonstrated \textcolor{red}{high computational efficiency} for elliptic equations, elasticity, and incompressible flow through tensor-product operator evaluation and SIMD vectorization~\cite{kronbichler2012generic,bergbauer2025high,brown2021libceed,franco2020high,africa2024deal,africa2023matrix}. \textcolor{blue}{Matrix-free methods have been combined with multigrid for nonlinear elasticity~\cite{davydov2020matrix}, and Kolditz et al.~\cite{kolditz2026adaptive} use iterated fixed-stress splitting with matrix-free geometric multigrid to couple pressure with a phase-field fracture system on adaptive meshes.} \textcolor{blue}{Kolditz et al.\ compare wall-clock time per step against an assembled AMG configuration for low-order elements, without hardware-counter measurements, and report parallel scaling up to 64 cores.}

\textcolor{blue}{In this paper we develop a fully matrix-free, high-order} \textcolor{red}{solution strategy for the} \textcolor{blue}{classical two-field} \textcolor{red}{linear Biot problem} \textcolor{blue}{based on iterated fixed-stress splitting, implemented in \lifex{}~\cite{bucelli2025lifex}, a finite element library for cardiac simulations, on the matrix-free infrastructure of \texttt{deal.II}~\cite{africa2024deal}. First, all operators of the coupled system, including both coupling terms, are evaluated by sum-factorized, SIMD-vectorized cell kernels, so the coupling requires neither a coupling matrix nor a projection between the displacement and pressure spaces. Second, the flow and mechanics subproblems are solved by GMRES with Chebyshev--Jacobi preconditioners~\cite{saad2003iterative,adams2003parallel}, which need only operator actions and cell-computed diagonals and, unlike multigrid, no mesh hierarchy (Section~\ref{subsec:preconditioner}). Third, we quantify the cost of this approach against an assembled solver with algebraic multigrid, using hardware-counter measurements of vectorization, memory traffic and arithmetic intensity on one core, and strong and weak scaling up to 1,152 cores, including the limit set by the single-level preconditioner. Strong scaling from 96 to 1,152 cores reaches 103\% parallel efficiency for 53 million degrees of freedom.}

\textcolor{blue}{We verify the solver with manufactured solutions and the classical Mandel consolidation benchmark~\cite{mandel1953consolidation}.} \textcolor{blue}{Together, the verification and performance tests assess} \textcolor{red}{the potential of matrix-free fixed-stress solvers for large-scale poroelasticity} \textcolor{blue}{and identify where their scalability can be improved.}

\textcolor{blue}{Section~\ref{sec:model} presents the linear Biot model, Section~\ref{sec:fixed_stress_formulation} the time discretization and the fixed-stress splitting, and Section~\ref{sec:solver} the matrix-free implementation.} Section~\ref{sec:numerical_examples} presents \textcolor{blue}{the verification and performance results.} \textcolor{blue}{Section~\ref{sec:conclusion} concludes.}

\section{\rev{Linear Biot Model}}
\label{sec:model}
\begin{revision}
	\subsection{\rev{Governing equations and boundary conditions}}
	Let $\Omega\subset\mathbb{R}^3$ be a bounded, open, connected Lipschitz domain occupied by a homogeneous porous elastic solid over $t\in[0,T]$. The unknowns are the \textcolor{blue}{solid displacement} $\boldsymbol u:\Omega\times[0,T]\to\mathbb{R}^3$ and the pore pressure $p:\Omega\times[0,T]\to\mathbb{R}$. We denote the spatial coordinate by $\boldsymbol x=(x,y,z)^T$ and $\boldsymbol u=(u_x,u_y,u_z)^T$. The linearized strain, effective elastic stress, total stress, Darcy flux, and increment of fluid content per unit bulk volume $\zeta$ are \textcolor{blue}{given respectively by}
	\begin{subequations}\label{eq:constitutive_definitions}
		\begin{align}
			\boldsymbol\varepsilon(\boldsymbol u)             & =\tfrac12\bigl(\nabla\boldsymbol u+\nabla\boldsymbol u^T\bigr),                              \\
			\boldsymbol\sigma(\boldsymbol u)                  & =2\mu\boldsymbol\varepsilon(\boldsymbol u)+\lambda(\nabla\!\cdot\boldsymbol u)\boldsymbol I, \\
			\boldsymbol\sigma_{\mathrm{tot}}(\boldsymbol u,p) & =\boldsymbol\sigma(\boldsymbol u)-\alpha p\boldsymbol I,                                     \\
			\boldsymbol q_D                                   & =-\boldsymbol\kappa\nabla p,                                                                 \\
			\zeta                                             & =c_0 p+\alpha\nabla\!\cdot\boldsymbol u.
		\end{align}
	\end{subequations}
	Here $\boldsymbol I$ denotes the identity tensor, $\lambda$ and $\mu$ are the Lam\'e coefficients, $\alpha\in[0,1]$ is the Biot coefficient, $c_0=1/M\ge0$ is the constrained specific storage, with Biot modulus $M$ ($M=\infty$ when $c_0=0$), and $\boldsymbol\kappa$ is the hydraulic mobility (intrinsic permeability divided by dynamic viscosity). The total stress $\boldsymbol\sigma_{\mathrm{tot}}$ follows Terzaghi's effective-stress principle in the form generalized by Biot~\cite{biot1941general}. Each test specifies $c_0$ directly.\footnote{For incompressible grains, $c_0=\phi_0c_f$, where $\phi_0$ is the initial porosity and $c_f$ is the fluid compressibility. This is the incompressible-grain limit ($K_s\to\infty$, $\alpha=1$) of the general relation $c_0=\phi_0c_f+(\alpha-\phi_0)/K_s$, where $K_s$ is the grain bulk modulus.}

	With a dot denoting a time derivative, the quasi-static momentum and fluid mass balances read
	\begin{subequations}\label{eq:linearized_strong}
		\begin{align}
			-\nabla\!\cdot\boldsymbol\sigma(\boldsymbol u)+\alpha\nabla p & =\boldsymbol f &  & \text{in }\Omega\times(0,T],\label{eq:linearized_momentum} \\
			\dot\zeta-\nabla\!\cdot(\boldsymbol\kappa\nabla p)            & =s             &  & \text{in }\Omega\times(0,T].\label{eq:linearized_flow}
		\end{align}
	\end{subequations}
	The displacement and pressure boundaries are partitioned as $\partial\Omega=\overline{\Gamma_u^D}\cup\overline{\Gamma_u^N}=\overline{\Gamma_p^D}\cup\overline{\Gamma_p^N}$, with disjoint interiors. We prescribe
	\begin{subequations}\label{eq:boundary_conditions}
		\begin{align}
			\boldsymbol u                                                  & =\boldsymbol g_u &  & \text{on }\Gamma_u^D, &
			\boldsymbol\sigma_{\mathrm{tot}}(\boldsymbol u,p)\boldsymbol n & =\boldsymbol t_N &  & \text{on }\Gamma_u^N,   \\
			p                                                              & =g_p             &  & \text{on }\Gamma_p^D, &
			\boldsymbol q_D\cdot\boldsymbol n                              & =q_N             &  & \text{on }\Gamma_p^N.
		\end{align}
	\end{subequations}
	Here $\boldsymbol n$ is the outward unit normal, \textcolor{blue}{$\boldsymbol f$ is the body-force density, $s$ is the fluid source per unit bulk volume, and positive $q_N$ denotes outward Darcy flux.} The initial conditions are
	\begin{equation}\label{eq:initial_conditions}
		\boldsymbol u(\cdot,0)=\boldsymbol u_0,\qquad p(\cdot,0)=p_0\qquad\text{in }\Omega,
	\end{equation}
	\textcolor{blue}{assumed compatible with the initial mechanical equilibrium and the boundary conditions}. For roller or symmetry conditions, the displacement constraint and complementary traction condition are imposed componentwise.

	\subsection{\rev{Weak formulation}}
	Define the affine trial spaces and homogeneous test spaces by
	\begin{align*}
		\boldsymbol V^t_{\boldsymbol g_u} & =\{\boldsymbol v\in[H^1(\Omega)]^3:\boldsymbol v=\boldsymbol g_u(t)\text{ on }\Gamma_u^D\}, \\
		\boldsymbol V_0                   & =\{\boldsymbol v\in[H^1(\Omega)]^3:\boldsymbol v=\boldsymbol0\text{ on }\Gamma_u^D\},       \\
		Q^t_{g_p}                         & =\{q\in H^1(\Omega):q=g_p(t)\text{ on }\Gamma_p^D\},                                        \\
		Q_0                               & =\{q\in H^1(\Omega):q=0\text{ on }\Gamma_p^D\},
	\end{align*}
	where the prescribed traces are assumed to admit $H^1$ liftings. \textcolor{blue}{We denote by $(\cdot,\cdot)_\Omega$ the scalar, vector, or tensor $L^2(\Omega)$ inner product and by $\langle\cdot,\cdot\rangle_{\Gamma}$ the corresponding boundary pairing. Given $(\boldsymbol u_0,p_0)$, the weak problem is to find, for almost every $t\in(0,T]$,} a sufficiently regular pair $(\boldsymbol u(t),p(t))\in\boldsymbol V^t_{\boldsymbol g_u}\times Q^t_{g_p}$ such that, for all $(\boldsymbol v,q)\in\boldsymbol V_0\times Q_0$,
	\begin{subequations}\label{eq:weak_form}
		\begin{align}
			a_u(\boldsymbol u,\boldsymbol v)-\alpha(p,\nabla\!\cdot\boldsymbol v)_\Omega    & =(\boldsymbol f,\boldsymbol v)_\Omega+\langle\boldsymbol t_N,\boldsymbol v\rangle_{\Gamma_u^N},\label{eq:weak_momentum} \\
			c_0(\dot p,q)_\Omega+\alpha(\nabla\!\cdot\dot{\boldsymbol u},q)_\Omega+a_p(p,q) & =(s,q)_\Omega-\langle q_N,q\rangle_{\Gamma_p^N}.\label{eq:weak_flow}
		\end{align}
	\end{subequations}
	The bilinear forms are
	\begin{subequations}\label{eq:bilinear_forms}
		\begin{align}
			a_u(\boldsymbol w,\boldsymbol v) & =2\mu(\boldsymbol\varepsilon(\boldsymbol w),\boldsymbol\varepsilon(\boldsymbol v))_\Omega+\lambda(\nabla\!\cdot\boldsymbol w,\nabla\!\cdot\boldsymbol v)_\Omega, \\
			a_p(r,q)                         & =(\boldsymbol\kappa\nabla r,\nabla q)_\Omega.
		\end{align}
	\end{subequations}
	We assume $\mu>0$, $3\lambda+2\mu>0$, \textcolor{blue}{a bounded, symmetric, uniformly positive definite $\boldsymbol\kappa$, displacement constraints that exclude rigid motions, and a pressure Dirichlet boundary $\Gamma_p^D$ of positive measure.} Korn's inequality then gives coercivity of $a_u$ on $\boldsymbol V_0$, as in~\cite{showalter2000diffusion}, and Poincar\'e's inequality gives coercivity of $a_p$ on $Q_0$. With componentwise constraints, $\boldsymbol V_0$ \textcolor{blue}{constrains only the corresponding components}. \textcolor{blue}{For sufficiently regular loads and boundary data, problem~\eqref{eq:weak_form} admits a unique weak solution with the initial fluid content determined by the compatible data in~\eqref{eq:initial_conditions}~\cite{showalter2000diffusion}.}

\end{revision}
\section{\rev{Discretization and Fixed-Stress Splitting}}
\label{sec:fixed_stress_formulation}
\begin{revision}

	\subsection{\rev{Discretization and algebraic system}}\label{subsec:discretization}
	Let $t^n=n\Delta t$, $n=0,\ldots,N$, with $\Delta t=T/N$. On a conforming hexahedral mesh $\mathcal T_h$ of $\Omega$ with mesh size $h$, let $\boldsymbol V_h\subset[H^1(\Omega)]^3$ and $Q_h\subset H^1(\Omega)$ be continuous tensor-product finite element spaces, with \textcolor{red}{finite element test spaces} $\boldsymbol V_{0,h}=\boldsymbol V_h\cap\boldsymbol V_0$ and $Q_{0,h}=Q_h\cap Q_0$. A $Q_j$ element uses the reference polynomial space $\mathbb Q_j$, of degree at most $j$ in each coordinate. \textcolor{red}{Different polynomial degrees are considered in the numerical examples, as specified in Section~\ref{sec:numerical_examples}.} For sufficiently smooth boundary data, we choose finite element liftings $\boldsymbol\ell_{u,h}^n$ and $\ell_{p,h}^n$ by nodal interpolation, and set $\boldsymbol V_{\boldsymbol g,h}^{\,n}=\boldsymbol\ell_{u,h}^n+\boldsymbol V_{0,h}$ and $Q_{g,h}^{\,n}=\ell_{p,h}^n+Q_{0,h}$, \textcolor{red}{the corresponding affine trial spaces satisfying the discrete Dirichlet data at time $t^n$}. \pz{For $n=1,\dots,N$, given the incoming fields $(\boldsymbol u_h^{n-1},p_h^{n-1})$, the exact backward Euler step solution $(\boldsymbol u_{h,\star}^n,p_{h,\star}^n)\in\boldsymbol V_{\boldsymbol g,h}^{\,n}\times Q_{g,h}^{\,n}$ satisfies}
	\begin{subequations}\label{eq:discrete}
		\begin{align}
			a_u(\pz{\boldsymbol u_{h,\star}^n},\boldsymbol v_h)-\alpha(\pz{p_{h,\star}^n},\nabla\!\cdot\boldsymbol v_h)_\Omega                  & =F_u^n(\boldsymbol v_h),\label{eq:discrete_momentum} \\
			\frac{c_0}{\Delta t}(\pz{p_{h,\star}^n}-p_h^{n-1},q_h)_\Omega+
			\frac{\alpha}{\Delta t}(\nabla\!\cdot(\pz{\boldsymbol u_{h,\star}^n}-\boldsymbol u_h^{n-1}),q_h)_\Omega+a_p(\pz{p_{h,\star}^n},q_h) & =F_p^n(q_h).\label{eq:discrete_flow}
		\end{align}
	\end{subequations}
	This holds for all $(\boldsymbol v_h,q_h)\in\boldsymbol V_{0,h}\times Q_{0,h}$. The functionals $F_u^n(\boldsymbol v_h)=(\boldsymbol f^n,\boldsymbol v_h)_\Omega\textcolor{red}{+\langle\boldsymbol t_N^n,\boldsymbol v_h\rangle_{\Gamma_u^N}}$ and $F_p^n(q_h)=(s^n,q_h)_\Omega\textcolor{red}{-\langle q_N^n,q_h\rangle_{\Gamma_p^N}}$ are the right-hand sides of~\eqref{eq:weak_momentum} and~\eqref{eq:weak_flow} evaluated at $t^n$. The liftings are already included in the affine trial functions.

	\begin{remark}[Expected convergence rates]\label{rem:discretization_rates}
		\textcolor{blue}{For sufficiently smooth exact solutions on quasi-uniform meshes, the spatial discretization is expected to converge in $L^2$ at order four for $Q_3$ displacement and order three for $Q_2$ pressure, and in the $H^1$ seminorm at order three for displacement.} \textcolor{blue}{With spatial error negligible, backward Euler gives first-order convergence in time for both fields.}
	\end{remark}

	When the prescribed initial fields are sufficiently regular, the discrete initial data are
	\begin{equation}\label{eq:discrete_initial}
		\boldsymbol u_h^0=\mathcal I_h\boldsymbol u_0,\qquad p_h^0=\mathcal I_h p_0,
	\end{equation}
	where $\mathcal I_h$ denotes nodal interpolation into the corresponding finite element space. \pz{For $n\ge1$, $(\boldsymbol u_h^n,p_h^n)$ denotes the iterate accepted by Algorithm~\ref{alg:fixed_stress}.}

	Let $\{\boldsymbol\varphi_i\}$ and $\{\psi_j\}$ be bases of $\boldsymbol V_{0,h}$ and $Q_{0,h}$, and define $B_{ji}=(\nabla\!\cdot\boldsymbol\varphi_i,\psi_j)_\Omega$. \pz{The vectors $\boldsymbol u_\star^n$ and $\boldsymbol p_\star^n$ contain the coefficients of $\boldsymbol u_{h,\star}^n-\boldsymbol\ell_{u,h}^n$ and $p_{h,\star}^n-\ell_{p,h}^n$. The vectors $\boldsymbol u^n$ and $\boldsymbol p^n$ contain the corresponding coefficients of the discrete initial fields at $n=0$ and the accepted iterates at $n\ge1$.} \textcolor{blue}{At each time level $n$,} multiplying the flow row by $\Delta t$ gives
	\begin{equation}\label{eq:block_system}
		\begin{bmatrix}
			\boldsymbol K       & -\alpha\boldsymbol B^T                     \\
			\alpha\boldsymbol B & c_0\boldsymbol M_p+\Delta t\boldsymbol A_p
		\end{bmatrix}
		\begin{bmatrix}\pz{\boldsymbol u_\star^n}\\\pz{\boldsymbol p_\star^n}\end{bmatrix}
		=
		\begin{bmatrix}\boldsymbol f_u^n\\\boldsymbol r_p^n\end{bmatrix}.
	\end{equation}
	Here $\boldsymbol K$, $\boldsymbol M_p$, and $\boldsymbol A_p$ represent $a_u$, the pressure mass product, and $a_p$, respectively. \textcolor{red}{The vectors} \textcolor{blue}{$\boldsymbol f_u^n$ and $\boldsymbol r_p^n$} \textcolor{red}{denote the corresponding} \textcolor{red}{right-hand sides, including contributions from the prescribed \textcolor{blue}{boundary} data.} Writing $\Delta\ell_{p,h}^n=\ell_{p,h}^n-\ell_{p,h}^{n-1}$ and $\Delta\boldsymbol\ell_{u,h}^n=\boldsymbol\ell_{u,h}^n-\boldsymbol\ell_{u,h}^{n-1}$, the load vectors are
	\begin{subequations}\label{eq:discrete_loads}
		\begin{align}
			(\boldsymbol f_u^n)_i & =F_u^n(\boldsymbol\varphi_i)-a_u(\boldsymbol\ell_{u,h}^n,\boldsymbol\varphi_i)+\alpha(\ell_{p,h}^n,\nabla\!\cdot\boldsymbol\varphi_i)_\Omega, \\
			\boldsymbol r_p^n     & =\Delta t\,\boldsymbol f_p^n+c_0\boldsymbol M_p\boldsymbol p^{n-1}+\alpha\boldsymbol B\boldsymbol u^{n-1}+\boldsymbol r_D^n,                  \\
			(\boldsymbol r_D^n)_j & =-c_0(\Delta\ell_{p,h}^n,\psi_j)_\Omega-\alpha(\nabla\!\cdot\Delta\boldsymbol\ell_{u,h}^n,\psi_j)_\Omega-\Delta t\,a_p(\ell_{p,h}^n,\psi_j).
		\end{align}
	\end{subequations}
	Here $(\boldsymbol f_p^n)_j=F_p^n(\psi_j)$.
	We denote by $\boldsymbol{\mathcal A}$ the matrix in~\eqref{eq:block_system} and by $\boldsymbol H_p=c_0\boldsymbol M_p+\Delta t\boldsymbol A_p$ its pressure block. \textcolor{blue}{Let $(\boldsymbol x_u,\boldsymbol x_p)$ solve the homogeneous system. Multiplying the two block rows by $\boldsymbol x_u^T$ and $\boldsymbol x_p^T$ and adding cancels the coupling terms and leaves $\boldsymbol x_u^T\boldsymbol K\boldsymbol x_u+\boldsymbol x_p^T\boldsymbol H_p\boldsymbol x_p=0$, so $\boldsymbol x_u=\boldsymbol 0$ and $\boldsymbol x_p=\boldsymbol 0$ by coercivity of $a_u$ and $a_p$. Thus $\boldsymbol{\mathcal A}$ is nonsingular and~\eqref{eq:discrete} has a unique solution $(\boldsymbol u_{h,\star}^n,p_{h,\star}^n)$ for the given history.}

	For large problems, direct solvers become infeasible, and block preconditioners for iterative monolithic solvers of~\eqref{eq:block_system} are built around the pressure Schur complement obtained by eliminating the displacement,
	\begin{equation}\label{eq:schur_complement}
		\boldsymbol H_p+\boldsymbol C_p,
		\qquad
		\boldsymbol C_p=\alpha^2\boldsymbol B\boldsymbol K^{-1}\boldsymbol B^T.
	\end{equation}
	Because $\boldsymbol C_p$ contains the inverse of the elasticity matrix, it is dense and each application requires an elasticity solve, so practical preconditioners replace $\boldsymbol K^{-1}$ by an approximation, typically AMG on the assembled elasticity block~\cite{white2011block,castelletto2016scalable,frigo2021efficient}.

	\subsection{\rev{Fixed-stress splitting}}
	\label{subsec:fixed_stress}
	Sequential splittings solve the flow and mechanics equations of~\eqref{eq:discrete} alternately within each time step~\cite{kim2011stability2,mikelic2013convergence,kraus2024fixed}\textcolor{blue}{: a flow step solves the mass balance~\eqref{eq:linearized_flow} for the pressure with the displacement taken from the previous iterate, and a mechanics step then solves the momentum balance~\eqref{eq:linearized_momentum} for the displacement with the new pressure fixed. The two steps are repeated until the coupled solution is reached. The difficulty lies in the flow step, because the fluid content $\zeta=c_0p+\alpha\nabla\!\cdot\boldsymbol u$ also depends on the volumetric strain $\nabla\!\cdot\boldsymbol u$, which changes during the iteration.} Defining the mean total stress $\sigma_v:=\operatorname{tr}\boldsymbol\sigma_{\mathrm{tot}}/3=K_{\mathrm{dr}}\nabla\!\cdot\boldsymbol u-\alpha p$ and the drained bulk modulus $K_{\mathrm{dr}}=\lambda+2\mu/3$, the flow equation~\eqref{eq:linearized_flow} can be written equivalently as~\cite{kim2011stability2}
	\begin{equation}\label{eq:flow_stress_form}
		\left(c_0+\frac{\alpha^2}{K_{\mathrm{dr}}}\right)\dot p+\frac{\alpha}{K_{\mathrm{dr}}}\dot\sigma_v-\nabla\!\cdot(\boldsymbol\kappa\nabla p)=s.
	\end{equation}
	\textcolor{blue}{The fixed-stress splitting assumes that $\sigma_v$ does not change during the flow step. Using the prefix $\delta$ to denote the change between consecutive fixed-stress iterates, we obtain}
	\begin{equation}\label{eq:stabilization}
		\delta\sigma_v=0
		\quad\Longrightarrow\quad
		\alpha\nabla\!\cdot\delta\boldsymbol u=S_{\mathrm{phys}}\delta p,
		\qquad S_{\mathrm{phys}}:=\frac{\alpha^2}{K_{\mathrm{dr}}}.
	\end{equation}
	\textcolor{blue}{The change in fluid content, $\delta\zeta=c_0\delta p+\alpha\nabla\!\cdot\delta\boldsymbol u$, therefore becomes $\delta\zeta=(c_0+S_{\mathrm{phys}})\delta p$: the flow step sees an additional storage coefficient $S_{\mathrm{phys}}$, and the unknown strain no longer appears. The stress is held fixed only in this approximation; the subsequent mechanics step updates the displacement and the stress.} The added storage term involves only the pressure mass operator, so no inverse of the elasticity operator is formed. \textcolor{blue}{The fixed-stress iteration converges for every $\Delta t>0$ under the conditions discussed in Section~\ref{subsec:theory}}~\cite{kim2011stability2,mikelic2013convergence}.

	We now express the fixed-stress splitting in terms of the \textcolor{red}{coupled} block system~\eqref{eq:block_system}. At $t^n$, let $(\boldsymbol u_h^{n,k},p_h^{n,k})$ denote the iterates after $k=0,1,\ldots$ fixed-stress iterations, called sweeps. The initial iterate is taken from the previous time level, with essential boundary values updated to $t^n$. The vectors $\boldsymbol u^{n,k}$ and $\boldsymbol p^{n,k}$ contain the coefficients of the homogeneous parts, using the liftings at $t^n$ as in~\eqref{eq:block_system}.

	With $\boldsymbol w^{n,k}=[\boldsymbol u^{n,k};\boldsymbol p^{n,k}]$ and $\boldsymbol b^n=[\boldsymbol f_u^n;\boldsymbol r_p^n]$, a splitting $\boldsymbol{\mathcal A}=\boldsymbol{\mathcal P}-\boldsymbol{\mathcal N}$ defines the iteration
	\begin{equation}\label{eq:splitting_iteration}
		\textcolor{blue}{\boldsymbol{\mathcal P}\bigl(\boldsymbol w^{n,k+1}-\boldsymbol w^{n,k}\bigr)
		=\boldsymbol b^n-\boldsymbol{\mathcal A}\boldsymbol w^{n,k}},
	\end{equation}
	\pz{whose unique fixed point is the solution $(\boldsymbol u_\star^n,\boldsymbol p_\star^n)$ of~\eqref{eq:block_system}.} To obtain separate flow and mechanics solves, we choose an upper block-triangular preconditioner and approximate the Schur-complement contribution $\boldsymbol C_p$ by the local pressure mass term $S\boldsymbol M_p$, with stabilization parameter $S>0$:
	\begin{equation}\label{eq:fixed_stress_splitting}
		\boldsymbol{\mathcal P}=
		\begin{bmatrix}
			\boldsymbol K & -\alpha\boldsymbol B^T           \\
			\boldsymbol 0 & \boldsymbol H_p+S\boldsymbol M_p
		\end{bmatrix},
		\qquad
		\boldsymbol{\mathcal N}=
		\begin{bmatrix}
			\boldsymbol 0        & \boldsymbol 0    \\
			-\alpha\boldsymbol B & S\boldsymbol M_p
		\end{bmatrix},
	\end{equation}
	and~\eqref{eq:splitting_iteration} becomes the sweep\textcolor{blue}{, for $n=1,\dots,N$ and $k=0,1,\dots$,}
	\begin{subequations}\label{eq:fixed_stress_block}
		\begin{align}
			\bigl[(c_0+S)\boldsymbol M_p+\Delta t\boldsymbol A_p\bigr]\boldsymbol p^{n,k+1}
			 & =\boldsymbol r_p^n-\alpha\boldsymbol B\boldsymbol u^{n,k}
			+S\boldsymbol M_p\boldsymbol p^{n,k},\label{eq:fixed_stress_block_flow} \\
			\boldsymbol K\boldsymbol u^{n,k+1}
			 & =\boldsymbol f_u^n+\alpha\boldsymbol B^T\boldsymbol p^{n,k+1}.
			\label{eq:fixed_stress_block_mechanics}
		\end{align}
	\end{subequations}
	\textcolor{blue}{The stabilization appears as $S\boldsymbol M_p\boldsymbol p^{n,k+1}$ on the left and $S\boldsymbol M_p\boldsymbol p^{n,k}$ on the right, so it acts on the pressure increment between successive sweeps and vanishes at convergence.} For $S=S_{\mathrm{phys}}$, this is exactly the constant-$\sigma_v$ closure of the fixed-stress \textcolor{blue}{splitting}. Other admissible values tune the same \textcolor{blue}{splitting} numerically~\cite{storvik2019optimization}. \textcolor{blue}{In matrix form, the} fixed-stress splitting is a modified Richardson iteration for~\eqref{eq:block_system}, preconditioned by the block-triangular matrix $\boldsymbol{\mathcal P}$~\cite{storvik2020richardson} (see also~\cite{castelletto2015accuracy,white2016block}).

	In variational form, \textcolor{blue}{for $n=1,\dots,N$ and $k=0,1,\dots$,} the flow step finds $p_h^{n,k+1}\in Q_{g,h}^{\,n}$ such that
	\begin{subequations}\label{eq:fixed_stress_variational}
		\begin{align}
			 & \frac{c_0+S}{\Delta t}(p_h^{n,k+1}-p_h^{n-1},q_h)_\Omega
			+a_p(p_h^{n,k+1},q_h)\nonumber                              \\
			 & \quad=F_p^n(q_h)
			-\frac{\alpha}{\Delta t}\bigl(\nabla\!\cdot(\boldsymbol u_h^{n,k}-\boldsymbol u_h^{n-1}),q_h\bigr)_\Omega
			+\frac{S}{\Delta t}(p_h^{n,k}-p_h^{n-1},q_h)_\Omega
			\label{eq:stabilized_flow}
		\end{align}
		for all $q_h\in Q_{0,h}$. The mechanics step then finds $\boldsymbol u_h^{n,k+1}\in\boldsymbol V_{\boldsymbol g,h}^{\,n}$ such that
		\begin{equation}\label{eq:fixed_stress_mechanics}
			a_u(\boldsymbol u_h^{n,k+1},\boldsymbol v_h)
			=
			F_u^n(\boldsymbol v_h)+\alpha(p_h^{n,k+1},\nabla\!\cdot\boldsymbol v_h)_\Omega
			\qquad\forall\boldsymbol v_h\in\boldsymbol V_{0,h}.
		\end{equation}
	\end{subequations}
	\textcolor{blue}{Here $F_p^n$ and $F_u^n$ include the Neumann terms defined in Section~\ref{subsec:discretization}.}

	Because the liftings vanish at unconstrained degrees of freedom, $\boldsymbol p^{n,k}$ and $\boldsymbol u^{n,k}$ are the nodal coefficients there, and, with the Euclidean norm $\|\cdot\|_2$, \pz{the fixed-stress tolerance is met when}
	\begin{equation}\label{eq:fixed_stress_stop}
		\begin{aligned}
			& \eta_p^{n,k+1}=\frac{\|\boldsymbol p^{n,k+1}-\boldsymbol p^{n,k}\|_2}{\|\boldsymbol p^{n,k+1}\|_2},\qquad \eta_u^{n,k+1}=\frac{\|\boldsymbol u^{n,k+1}-\boldsymbol u^{n,k}\|_2}{\|\boldsymbol u^{n,k+1}\|_2}, \\
			& \eta_{\mathrm{FS}}^{n,k+1}:=\max\{\eta_p^{n,k+1},\eta_u^{n,k+1}\} \le \varepsilon_{\mathrm{FS}},
		\end{aligned}
	\end{equation}
	using the unscaled increment when a denominator is numerically zero. Algorithm~\ref{alg:fixed_stress} summarizes one time step, with at most $k_{\max}$ sweeps.

	\RestyleAlgo{ruled}
	\begin{algorithm}[H]
		\caption{Iterated fixed-stress scheme at time $t^n$}
		\label{alg:fixed_stress}
		\KwIn{$(\boldsymbol u_h^{n-1},p_h^{n-1})$, $\Delta t$, $S$, $\varepsilon_{\mathrm{FS}}$, $k_{\max}$}
		initialize $(\boldsymbol u_h^{n,0},p_h^{n,0})$ from the previous time level\;
		\textcolor{red}{enforce the Dirichlet data at $t^n$ on the initial guess if they are time-dependent}\;
		\For{$k=0,\ldots,k_{\max}-1$}{
			flow step: solve~\eqref{eq:stabilized_flow} for $p_h^{n,k+1}$\;
			mechanics step: solve~\eqref{eq:fixed_stress_mechanics} for $\boldsymbol u_h^{n,k+1}$\;
			\If{$\varepsilon_{\mathrm{FS}}>0$ and~\eqref{eq:fixed_stress_stop} holds}{
				\textbf{break}\;
			}
		}
		set $(\boldsymbol u_h^n,p_h^n)$ to the last iterate\;
	\end{algorithm}

	If the tolerance is still unmet after $k_{\max}$ sweeps, the time step accepts the last iterate.

	\subsection{\textcolor{blue}{Convergence of the fixed-stress iteration}}
	\label{subsec:theory}
	\begingroup
	With exact flow and mechanics solves and the same coupling bilinear form, once the mechanics iterate is equilibrated with the current load, the coefficient error $\boldsymbol e_p^{n,k}:=\boldsymbol p^{n,k}-\pz{\boldsymbol p_\star^n}$ satisfies
	\begin{equation}\label{eq:fixed_stress_error_propagation}
		(\boldsymbol H_p+S\boldsymbol M_p)\boldsymbol e_p^{n,k+1}
		=
		(S\boldsymbol M_p-\boldsymbol C_p)\boldsymbol e_p^{n,k}.
	\end{equation}
	If $\boldsymbol C_p$ were used in place of $S\boldsymbol M_p$, one sweep after an equilibrated mechanics step would be exact; too little stabilization may fail, and too much may slow convergence.

	For $S\ge S_{\mathrm{phys}}$, the error propagator in~\eqref{eq:fixed_stress_error_propagation} has eigenvalues in $[0,1)$ (Appendix~\ref{app:fixed_stress_theory}). This sufficient choice is not sharp: the classical convergence result below permits $S\ge S_{\mathrm{phys}}/2$. Let $\kappa_0>0$ satisfy $\boldsymbol\xi^T\boldsymbol\kappa\boldsymbol\xi\ge\kappa_0|\boldsymbol\xi|^2$, and let $C_\Omega$ satisfy $\|q\|_{L^2(\Omega)}\le C_\Omega\|\nabla q\|_{L^2(\Omega)}$ for $q\in Q_0$.

	\begin{proposition}[Fixed-stress contraction~\cite{mikelic2013convergence,storvik2019optimization}]\label{prop:fixed_stress}
		Assume $\alpha>0$ and exact flow and mechanics solves with the same coupling bilinear form. \pz{Let $e_p^{n,k}:=p_h^{n,k}-p_{h,\star}^n$, where $p_{h,\star}^n$ is the pressure in the exact step solution of~\eqref{eq:discrete} for the same incoming fields as the iterates.} If
		\begin{equation}\label{eq:fixed_stress_sufficient}
			S\ge\frac{\alpha^2}{2K_{\mathrm{dr}}},
		\end{equation}
		then, for every $k\ge1$,
		\begin{equation}\label{eq:fixed_stress_contraction_basic}
			\|e_p^{n,k+1}\|_{L^2(\Omega)}^2
			\le
			\frac{S}{S+2c_0+2\Delta t\,\kappa_0/C_\Omega^2}\,
			\|e_p^{n,k}\|_{L^2(\Omega)}^2 .
		\end{equation}
	\end{proposition}

	\textcolor{blue}{For completeness, Appendix~\ref{app:fixed_stress_theory} gives the proof, together with a sharper estimate under an additional divergence-lifting assumption.}

	The physical value $S=S_{\mathrm{phys}}$ satisfies this condition and is used in all computations. For fixed material coefficients and $\Delta t$, the bound is independent of $h$. Test~1 in Section~\ref{sec:verification} reports fixed-stress sweep counts under spatial refinement alongside the discretization errors. The basic estimate becomes pessimistic when storage and time-scaled diffusion are small relative to the stabilization.
	\endgroup

\end{revision}
\section{\rev{Matrix-Free Implementation}}
\label{sec:solver}
\begin{revision}
	After the splitting of Section~\ref{sec:fixed_stress_formulation}, each sweep needs only the actions of $\boldsymbol K$, $\boldsymbol H_p+S\boldsymbol M_p$, and the two couplings, all of which are sums of cell integrals. \textcolor{blue}{The flow and mechanics steps of each sweep are solved by preconditioned GMRES (generalized minimal residual method).}

	\subsection{\rev{Sum-factorized cell kernels}}
	\label{subsec:matrix_free}
	Matrix-free evaluation forms neither the global matrix nor cell matrices~\cite{kronbichler2012generic,kronbichler2018performance,africa2023matrix}. On each cell $\tau\in\mathcal T_h$, the local action of the operator is computed as
	\begin{equation}\label{eq:cell_action}
		\boldsymbol y^{\tau}=\boldsymbol G^T\,\mathcal D^{\tau}\bigl(\boldsymbol G\,\boldsymbol c^{\tau}\bigr):
	\end{equation}
	the local coefficients $\boldsymbol c^{\tau}$ are interpolated to the quadrature points by $\boldsymbol G$, transformed pointwise by $\mathcal D^{\tau}$ (coefficients, Jacobian factors, and quadrature weights), integrated against the test functions by $\boldsymbol G^T$, and scattered; the evaluation and pointwise maps depend on the field. The two field operators are defined through the duality pairings
	\begin{equation}\label{eq:field_operators}
		\langle\mathcal A_u\boldsymbol v_h,\boldsymbol z_h\rangle=a_u(\boldsymbol v_h,\boldsymbol z_h),
		\qquad
		\langle\mathcal A_{p,S}r_h,q_h\rangle=\frac{c_0+S}{\Delta t}(r_h,q_h)_\Omega+a_p(r_h,q_h),
	\end{equation}
	for $\boldsymbol v_h,\boldsymbol z_h\in\boldsymbol V_{0,h}$ and $r_h,q_h\in Q_{0,h}$. Here $\boldsymbol J_{\tau}=DF_{\tau}$ is the Jacobian of the reference-to-cell map $F_{\tau}$, and $\widehat w_g$ is a reference quadrature weight. For mechanics, $\mathcal D^{\tau}$ maps reference gradients to $\boldsymbol\varepsilon$ through $\boldsymbol J_{\tau}^{-T}$, forms $2\mu\boldsymbol\varepsilon+\lambda(\operatorname{tr}\boldsymbol\varepsilon)\boldsymbol I$, and multiplies by $\boldsymbol J_{\tau}^{-1}$ and $\widehat w_g|\det\boldsymbol J_{\tau}|$; this applies $\mathcal A_u$, whose matrix is $\boldsymbol K$. For pressure, it scales the value by $(c_0+S)/\Delta t$ and the physical gradient by $\boldsymbol\kappa$, with the same geometric factors; this applies $\mathcal A_{p,S}$, whose matrix is $((c_0+S)/\Delta t)\boldsymbol M_p+\boldsymbol A_p$, the flow block in~\eqref{eq:fixed_stress_block_flow} divided by $\Delta t$.

	Let $\widehat\phi_i$, $i=1,\ldots,n_{1\mathrm D}$, be one-dimensional Lagrange basis functions and $\widehat x_a$, $a=1,\ldots,n_q$, one-dimensional Gauss points. Since, on hexahedral meshes, shape functions and Gauss rules are tensor products, $\boldsymbol G$ factorizes into one-dimensional matrices $\boldsymbol\Phi_{ai}=\widehat\phi_i(\widehat x_a)$ and $\boldsymbol\Phi'_{ai}=\widehat\phi_i'(\widehat x_a)$ (sum factorization)~\cite{kronbichler2012generic,kronbichler2018performance}; for the values,
	\begin{equation}\label{eq:sum_factorization}
		\boldsymbol\Phi\otimes\boldsymbol\Phi\otimes\boldsymbol\Phi
		=\bigl(\boldsymbol\Phi\otimes\boldsymbol I_q\otimes\boldsymbol I_q\bigr)
		\bigl(\boldsymbol I_n\otimes\boldsymbol\Phi\otimes\boldsymbol I_q\bigr)
		\bigl(\boldsymbol I_n\otimes\boldsymbol I_n\otimes\boldsymbol\Phi\bigr),
	\end{equation}
	with identities $\boldsymbol I_n,\boldsymbol I_q$ of sizes $n_{1\mathrm D},n_q$, and each gradient component replaces one $\boldsymbol\Phi$ by $\boldsymbol\Phi'$. \textcolor{blue}{With} $n_q=n_{1\mathrm D}$ in $d=3$ dimensions, applying $\boldsymbol G$ in this factorized form costs $\mathcal O(d\,n_{1\mathrm D}^{d+1})$ operations per cell instead of $\mathcal O(n_{1\mathrm D}^{2d})$, that is, $\mathcal O(d\,n_{1\mathrm D})$ per degree of freedom. \textcolor{blue}{A} product with the assembled matrix costs $\mathcal O(n_{1\mathrm D}^{d})$ operations per degree of freedom, one per nonzero entry in its row. { Only vectors, the one-dimensional tables, geometry and index data, constraints, inverse diagonals, and Chebyshev coefficients are stored; field and coupling values are recomputed at each use.} Because the cell work stays in cache \textcolor{blue}{and no sparse matrix is stored}, memory traffic consists mainly of vector entries~\cite{kronbichler2018performance}\textcolor{blue}{, which raises the arithmetic intensity} (Test~3, Section~\ref{sec:kernel}). Cells are processed in SIMD batches \textcolor{red}{within each subproblem}, and the \texttt{deal.II} method \texttt{MatrixFree::loop} imports ghost values before and compresses contributions after the cell loop. We now combine these actions into one fixed-stress sweep.

	\subsection{\rev{Application to the fixed-stress sweep}}
	\label{subsec:sweep}
	Figure~\ref{fig:fixed_stress_workflow} shows how the fixed-stress sweep~\eqref{eq:fixed_stress_block} is executed without stored matrices. Field-operator actions use the cell kernels of Section~\ref{subsec:matrix_free}, while coupling contributions are fused into the right-hand-side loops. In one sweep, the flow stage assembles its right-hand side and solves the pressure system, the new pressure is frozen and its ghost values updated, and the mechanics stage assembles its right-hand side and solves the displacement system; evaluating the stopping criterion then requires global reductions.

	\begin{figure}[!t]
		\centering
		\includegraphics[width=\linewidth]{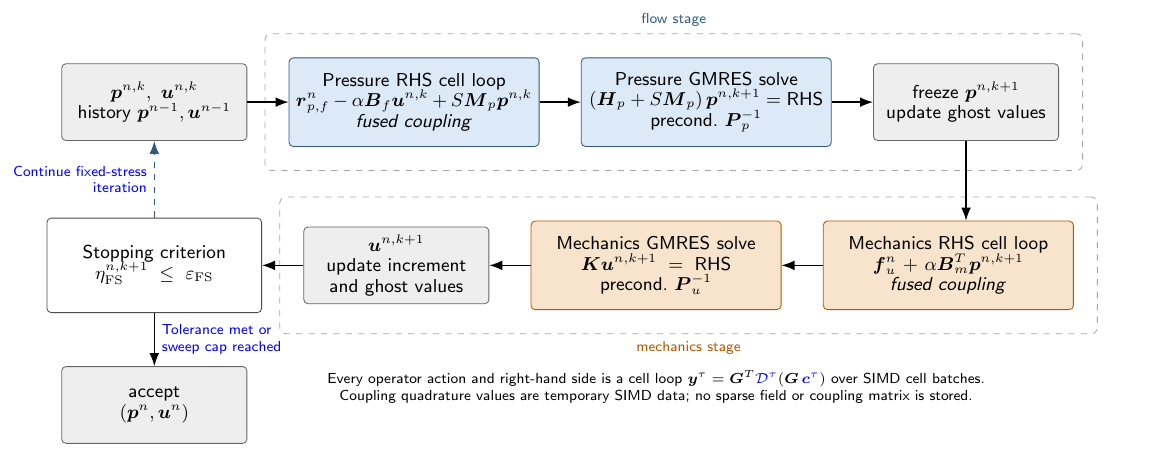}
		\caption{Data flow of one matrix-free fixed-stress sweep~\eqref{eq:fixed_stress_block}, with the quadrature-defined coupling actions $\boldsymbol B_f$ and $\boldsymbol B_m^T$ of~\eqref{eq:quadrature_coupling_actions}. Both coupling terms are fused into the corresponding right-hand-side cell loops.}
		\label{fig:fixed_stress_workflow}
	\end{figure}

	\paragraph{Coupling evaluation}
	\begingroup
	Each right-hand-side loop evaluates the source field at the receiving field's quadrature points. For a receiving field of polynomial degree $r$, we use a tensor-product Gauss rule with $r+1$ points per coordinate direction. With the bases $\{\boldsymbol\varphi_i\}$ and $\{\psi_j\}$ used in~\eqref{eq:block_system}, the coupling actions are
	\begin{equation}\label{eq:quadrature_coupling_actions}
		(\boldsymbol B_\chi)_{ji}=\sum_{g\in\mathcal Q_\chi}w_g^\chi\,(\nabla\!\cdot\boldsymbol\varphi_i)(\boldsymbol x_g^\chi)\,\psi_j(\boldsymbol x_g^\chi),
		\qquad\chi\in\{f,m\},
	\end{equation}
	where $\mathcal Q_f$ and $\mathcal Q_m$ index the pressure and mechanics quadrature points over all cells, with physical weights $w_g^\chi$. The actions $\boldsymbol B_f$ and $\boldsymbol B_m^T$ replace $\boldsymbol B$ and $\boldsymbol B^T$ in~\eqref{eq:fixed_stress_block}, respectively. \textcolor{blue}{Here $\boldsymbol B_m^T$ acts} \textcolor{red}{from pressure to mechanics}\textcolor{blue}{, whereas $\boldsymbol B_f$} \textcolor{red}{maps a displacement increment to the pressure test space.} In Figure~\ref{fig:fixed_stress_workflow}, $\boldsymbol r_{p,f}^n$ contains the pressure history and load terms evaluated with the pressure rule, including $\alpha\boldsymbol B_f\boldsymbol u^{n-1}$.

	\textcolor{blue}{In the flow right-hand side, the volumetric-strain increment $\nabla\!\cdot(\boldsymbol u_h^{n,k}-\boldsymbol u_h^{n-1})$ is evaluated directly at the pressure quadrature points, without projection onto the pressure space; the mechanics loop evaluates the updated pressure at the mechanics quadrature points. Intermediate values are kept only in temporary SIMD buffers for the current cell batch. Because the two quadrature rules differ, $\boldsymbol B_f$ and $\boldsymbol B_m^T$ are algebraic transposes only when both rules integrate the coupling integrand exactly.}
	\endgroup

	\paragraph{Essential boundary conditions}
	\textcolor{blue}{Both subproblems are solved for homogeneous corrections, with identity action on constrained entries; this is equivalent to elimination on the free degrees of freedom (Appendix~\ref{app:mms_solver}). All meshes are globally refined, so only essential-boundary constraints occur.}

	\FloatBarrier

	\subsection{\rev{Preconditioning with operator actions only}}
	\label{subsec:preconditioner}
	\textcolor{blue}{Geometric multigrid is the usual preconditioner of state-of-the-art matrix-free solvers and can be applied in a fully matrix-free setting~\cite{davydov2020matrix,kolditz2026adaptive,africa2023matrix}, but it requires a hierarchy of nested meshes and transfer operators. Such a hierarchy is easy to build for the idealized geometries tested here, but not for our target application, cardiac poromechanics, where patient-specific mesh generation is often a bottleneck and the coarsest mesh must still resolve fine geometric detail. We therefore use single-level Chebyshev--Jacobi preconditioning, which requires only operator actions and a cell-computed diagonal.}

	For either subproblem (mechanics, or \textcolor{red}{the stabilized flow operator}), let $\boldsymbol A$ denote the symmetric positive definite matrix that would represent its operator if assembled on the free degrees of freedom. Let $\boldsymbol D=\operatorname{diag}(\boldsymbol A)$. For the Chebyshev degree $m\ge1$, Chebyshev--Jacobi applies
	\begin{equation}\label{eq:chebyshev}
		\boldsymbol P_{\mathrm{Cheb}}^{-1}=\boldsymbol D^{-1}\pi_{m-1}(\boldsymbol A\boldsymbol D^{-1}),
	\end{equation}
	where $\pi_{m-1}$ is the degree-$(m-1)$ approximate-inverse polynomial \textcolor{blue}{on a spectral interval}, defined in~Appendix~\ref{app:mms_solver}~\cite{saad2003iterative,adams2003parallel}. We denote the flow and mechanics preconditioners by $\boldsymbol P_p$ and $\boldsymbol P_u$, respectively (Figure~\ref{fig:fixed_stress_workflow}). The diagonal is accumulated from cell contributions, and a three-term recurrence applies the polynomial using the field kernels of Section~\ref{subsec:matrix_free}, diagonal scalings and vector updates. \textcolor{blue}{The upper bound of this interval is estimated by Lanczos iterations and need not enclose the full spectrum.} \textcolor{blue}{Convergence is assessed using the GMRES residual criterion.} \textcolor{blue}{See the online documentation of \texttt{deal.II}~\cite{africa2024deal}}\footnote{\href{https://dealii.org/developer/doxygen/deal.II/classPreconditionChebyshev.html}{\texttt{PreconditionChebyshev} class reference}.} for additional details.

	\textcolor{blue}{For a fixed degree $m$, each preconditioner application requires $m-1$ operator evaluations. Including the GMRES matrix--vector product gives approximately $m$ evaluations per iteration, excluding setup and residual checks.} \textcolor{blue}{With this single-level preconditioner, the iteration count can grow under mesh refinement.} Appendix~\ref{app:mms_solver} gives the spectral estimation, degree selection and supporting bounds.

\end{revision}

\section{Numerical \textcolor{red}{Tests}}
\label{sec:numerical_examples}

\begin{revision}
	\begingroup
	\textcolor{blue}{Tests~1 and~2 verify the accuracy of the matrix-free fixed-stress solver, and Tests~3 and~4 quantify its computational cost on one core and in distributed memory.} All tests use the linear Biot model with two-way coupling and $\alpha=1$. All computations use \lifex{} 2.1.0~\cite{bucelli2025lifex}, built on top of \texttt{deal.II} 9.8.0--pre~\cite{africa2024deal}. \textcolor{blue}{Solver settings for all tests, including the assembled reference, are listed in Appendix~\ref{app:mms_solver}, and the build and profiling setup of Test~3 in Appendix~\ref{app:simd_config}.}
	\endgroup
\end{revision}

\subsection{\rev{Verification}}

\subsubsection{Test 1: Manufactured-solution verification}
\label{sec:verification}

\begin{revision}
	\textcolor{blue}{Test~1 checks the spatial and temporal convergence rates stated in Remark~\ref{rem:discretization_rates}.} We use the method of manufactured solutions on the nondimensional domain $\Omega=(0,1)^3$, following Storvik et al.~\cite{storvik2019optimization}, with continuous $Q_3$ displacement and $Q_2$ pressure elements on uniformly refined hexahedral meshes. \textcolor{blue}{This mixed-degree pair tests the high-order field and coupling kernels. It is a Taylor--Hood pair, but the well-posedness of each backward-Euler step follows from the coercivity of $a_u$ and $a_p$ (Section~\ref{subsec:discretization}); the different degrees are chosen to balance the third-order displacement error in the $H^1$ seminorm with the third-order pressure error in $L^2$.} The common parameters are $\alpha=1$, Young's modulus $E=1$, Poisson ratio $\nu=0.3$, $c_0=1$, and scalar mobility $\kappa=1$, with $\boldsymbol\kappa=\kappa\boldsymbol I$, giving $\lambda=0.576923$ and $\mu=0.384615$. Here $S=S_{\mathrm{phys}}=1.2$, while the smallest sufficient value in~\eqref{eq:fixed_stress_sufficient} is $0.6$. \textcolor{blue}{All time steps met the fixed-stress tolerance $10^{-8}$, evaluated on full nodal vectors.}

	For a scalar pressure and a vector displacement, we report the $L^2$ errors \textcolor{blue}{and the displacement $H^1$-seminorm error}
	\begin{equation}
		\mathcal E_{h,p}=\|p_h^N-p^{\mathrm{ex}}(T)\|_{L^2(\Omega)},\qquad
		\mathcal E_{h,u}=\|\boldsymbol u_h^N-\boldsymbol u^{\mathrm{ex}}(T)\|_{[L^2(\Omega)]^3},\qquad
		\textcolor{blue}{\mathcal E^{1}_{h,u}=|\boldsymbol u_h^N-\boldsymbol u^{\mathrm{ex}}(T)|_{[H^1(\Omega)]^3}},
	\end{equation}
	where $t^N=T$ and the superscript $\mathrm{ex}$ denotes the manufactured exact solution. The norms are evaluated by tensor-product Gauss quadrature with four points per direction for pressure and five for displacement. \textcolor{red}{For two successive discretizations with errors $e_1$ and $e_2$ and mesh sizes or time steps $h_1$ and $h_2$, the observed rate is computed as $\log(e_1/e_2)/\log(h_1/h_2)$.}
\end{revision}

\paragraph{Spatial convergence}
We consider
\begin{equation}
	p^{\mathrm{ex}}=t\,e^{x+y+z}, \qquad
	\boldsymbol u^{\mathrm{ex}}=t\,e^{x+y+z}
	\begin{bmatrix}1\\1\\1\end{bmatrix}.
\end{equation}
\textcolor{red}{For constant isotropic }\textcolor{blue}{mobility} \textcolor{red}{$\boldsymbol\kappa=\kappa\boldsymbol I$,} substitution of $(\boldsymbol u^{\mathrm{ex}},p^{\mathrm{ex}})$ into~\eqref{eq:linearized_strong} gives
\begin{equation}
	\boldsymbol f =
	\bigl[\alpha-(3\lambda+6\mu)\bigr]\,t\,e^{x+y+z}
	\begin{bmatrix}1\\1\\1\end{bmatrix}, \qquad
	s =
	\left(c_0 + 3\alpha - 3\kappa t\right)e^{x+y+z}.
\end{equation}
Dirichlet boundary conditions are imposed from the exact solution.
The calculations end at $T=1$ and use $\Delta t=0.1$. \textcolor{blue}{Because the exact fields are linear in time, backward Euler evaluates their time derivatives exactly, isolating the spatial error.}

\begin{figure}[!t]
	\begin{subfigure}{0.49\linewidth}
		\includegraphics[width=1\linewidth]
		{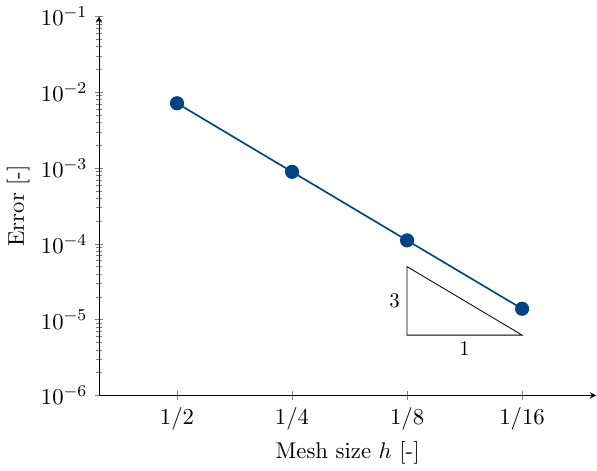}
		\caption{Pressure error.}
	\end{subfigure}
	\hfill
	\begin{subfigure}{0.49\linewidth}
		\includegraphics[width=1\linewidth]
		{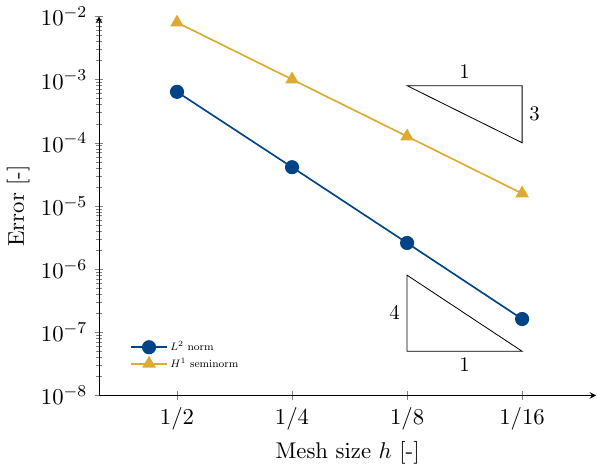}
		\caption{Displacement error.}
	\end{subfigure}
	\caption{Test~1: Spatial convergence. (a) Pressure $L^2$ error, third order. (b) Displacement $L^2$ error, fourth order, and \textcolor{blue}{$H^1$-seminorm error, third order.}}
	\label{fig:space_convergence}
\end{figure}

Figure~\ref{fig:space_convergence} and Table~\ref{tab:space_convergence} report the errors under uniform refinement from $h=1/2$ to $h=1/16$, where $h$ is the cell edge length. \textcolor{blue}{The observed $L^2$ convergence rates approach three for pressure and four for displacement. The rate in the displacement $H^1$ seminorm approaches three.} \textcolor{blue}{The mean fixed-stress sweep count remains between 8.8 and 9.3, with a maximum of 10 on every mesh.} This nearly constant coupling work is consistent with the $h$-independent bound in Proposition~\ref{prop:fixed_stress}.

\begin{table}[!hbt]
	\caption{Test~1: Spatial convergence results for pore pressure
		and displacement errors\textcolor{blue}{, including the displacement $H^1$ seminorm,} under mesh refinement ($Q_3$--$Q_2$ elements), with mean and maximum fixed-stress sweeps per time step.}
	\label{tab:space_convergence}
	\centering
	\fbox{
		\setlength{\tabcolsep}{3pt}
		\begin{tabular}{>{\small}l>{\small}l>{\small}l
			>{\small}l>{\small}l>{\small}l>{\small}l>{\small}l>{\small}l}
			\multicolumn{9}{c}{\small\bf Spatial
			convergence results}                                   \\[0.5ex]
			\hline\hline                                           \\[-2ex]
			$h$    & $\mathcal E_{h,p}$  & Rate
			       & $\mathcal E_{h,u}$  & Rate & \textcolor{blue}{$\mathcal E^{1}_{h,u}$} & \textcolor{blue}{Rate} & Mean FS & Max FS \\[0.5ex]
			\hline                                                 \\[-1.5ex]
			$1/2$  & $7.15\times10^{-3}$ & --
			       & $6.39\times10^{-4}$ & --   & \textcolor{blue}{$8.00\times10^{-3}$} & \textcolor{blue}{--} & 8.8     & 10     \\[0.5ex]
			$1/4$  & $8.90\times10^{-4}$ & 3.01
			       & $4.10\times10^{-5}$ & 3.96 & \textcolor{blue}{$1.01\times10^{-3}$} & \textcolor{blue}{2.99} & 9.2     & 10     \\[0.5ex]
			$1/8$  & $1.11\times10^{-4}$ & 3.00
			       & $2.59\times10^{-6}$ & 3.98 & \textcolor{blue}{$1.26\times10^{-4}$} & \textcolor{blue}{3.00} & 9.2     & 10     \\[0.5ex]
			$1/16$ & $1.39\times10^{-5}$ & 3.00
			       & $1.62\times10^{-7}$ & 4.00 & \textcolor{blue}{$1.58\times10^{-5}$} & \textcolor{blue}{3.00} & 9.3     & 10     \\[0.5ex]
			\hline
		\end{tabular}
	}
\end{table}
\FloatBarrier

\paragraph{Temporal convergence}
We use $p^{\mathrm{ex}}=t^2e^{x+y+z}$ and $\boldsymbol u^{\mathrm{ex}}=t^2e^{x+y+z}(1,1,1)^T$, with corresponding source terms
\begin{equation}
	\boldsymbol f =
	\bigl[\alpha-(3\lambda+6\mu)\bigr]\,t^2 e^{x+y+z}
	\begin{bmatrix}1\\1\\1\end{bmatrix}, \qquad
	s =
	\left(2c_0 t + 6\alpha t - 3\kappa t^2\right)
	e^{x+y+z}.
\end{equation}

\begin{figure}[!t]
	\begin{subfigure}{0.49\linewidth}
		\includegraphics[width=1\linewidth]
		{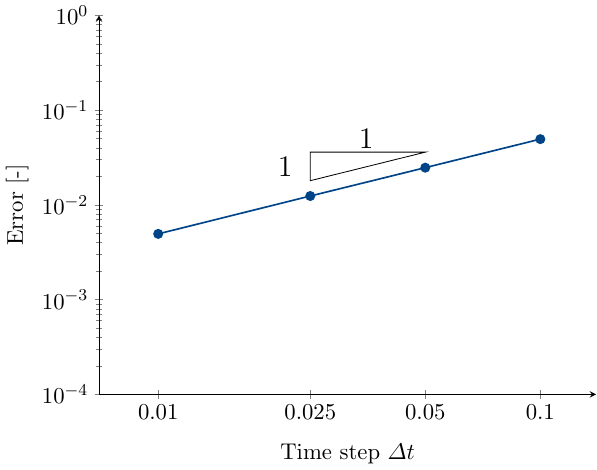}
		\caption{Pressure error.}
	\end{subfigure}
	\hfill
	\begin{subfigure}{0.49\linewidth}
		\includegraphics[width=1\linewidth]
		{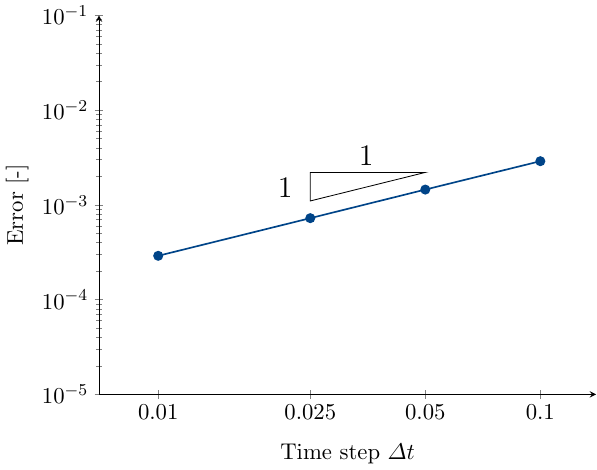}
		\caption{Displacement error.}
	\end{subfigure}
	\caption{Test~1: Temporal $L^2$-error convergence. Both pressure and displacement approach the first-order rate of backward Euler.}
	\label{fig:temporal_convergence}
\end{figure}

Figure~\ref{fig:temporal_convergence} and Table~\ref{tab:time_convergence} report the errors, denoted $\mathcal E^{\Delta t}_{h,p}$ and $\mathcal E^{\Delta t}_{h,u}$, at $T=1$ on the fixed mesh $h=1/8$, with 4,913 pressure and 46,875 displacement degrees of freedom. The sources use \textcolor{blue}{the} continuous time derivatives of the quadratic exact fields. \textcolor{blue}{Both fields converge at the first-order rate of backward Euler.} For comparison, the spatial-study errors on this mesh are smaller than the errors at the smallest time step by factors of 44 for pressure and 112 for displacement, so the spatial error has a negligible effect on the observed temporal rates. As $\Delta t$ \textcolor{blue}{decreases}, the mean sweep count \textcolor{blue}{increases} from 9.20 to 13.33 and the maximum from 10 to 15, consistent with Proposition~\ref{prop:fixed_stress}, whose contraction bound weakens as the time-scaled diffusion term decreases.

\begin{table}[!thb]
	\caption{Test~1: Temporal convergence results on the fixed mesh $h=1/8$ at $T=1$.}
	\label{tab:time_convergence}
	\centering
	\fbox{
		\setlength{\tabcolsep}{3pt}
		\begin{tabular}{>{\small}l>{\small}l>{\small}l
			>{\small}l>{\small}l}
			\multicolumn{5}{c}{\small\bf Temporal
			convergence results}                                                                   \\[0.5ex]
			\hline\hline                                                                           \\[-2ex]
			$\Delta t$          & $\mathcal E^{\Delta t}_{h,p}$       & Rate
			                    & \rev{$\mathcal E^{\Delta t}_{h,u}$} & Rate                       \\[0.5ex]
			\hline                                                                                 \\[-1.5ex]
			$1.00\times10^{-1}$ & $4.94\times10^{-2}$
			                    & --                                  & $2.89\times10^{-3}$ & --   \\[0.5ex]
			$5.00\times10^{-2}$ & $2.47\times10^{-2}$
			                    & 1.00                                & $1.45\times10^{-3}$ & 1.00 \\[0.5ex]
			$2.50\times10^{-2}$ & $1.24\times10^{-2}$
			                    & 1.00                                & $7.24\times10^{-4}$ & 1.00 \\[0.5ex]
			$1.00\times10^{-2}$ & $4.94\times10^{-3}$
			                    & 1.00                                & $2.90\times10^{-4}$ & 1.00 \\[0.5ex]
			\hline
		\end{tabular}
	}
\end{table}

\FloatBarrier
\subsubsection{Test 2: Mandel consolidation benchmark}
\label{sec:mandel}

\begin{figure}[!t]
	\centering
	\includegraphics[width=0.75\linewidth] {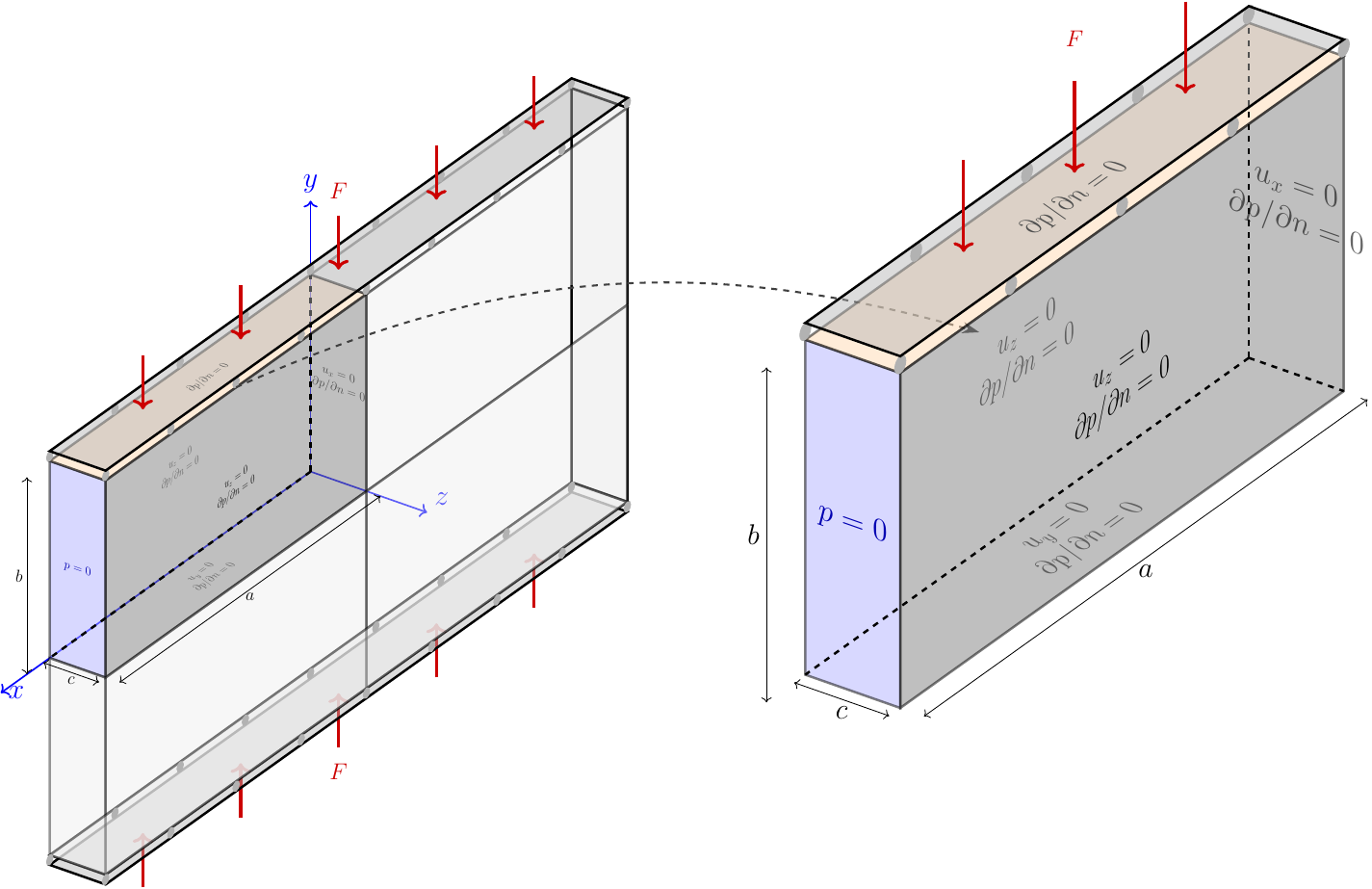}
	\caption{\rev{Test~2: Classical Mandel geometry and symmetry reduction. The arrows labelled $F$ denote compressive loading with nominal stress $\sigma_0$, and $\partial p/\partial n=0$ denotes zero normal Darcy flux for the scalar mobility used here; the computation prescribes the analytical plate displacement (Table~\ref{tab:mandel}).}
	}
	\label{fig:mandel_geometry}
\end{figure}

Test~2 verifies the coupled consolidation response and Mandel--Cryer pressure overshoot against the classical Mandel solution~\cite{mandel1953consolidation} (Figure~\ref{fig:mandel_geometry}; Appendix~\ref{app:mandel_reference}).

\begin{revision}
	By symmetry, the specimen $(-a,a)\times(-b,b)\times(0,c)$ in Figure~\ref{fig:mandel_geometry} is reduced to the quarter domain $(0,a)\times(0,b)\times(0,c)$, with $a=b=1$\,m and $c=0.1$\,m, which is discretized using a $20\times20\times2$ structured hexahedral mesh with $Q_2$ displacement and $Q_1$ pressure elements. The $Q_2$--$Q_1$ pair provides a lower-order verification case whose coupling terms are integrated exactly on this affine mesh. \textcolor{blue}{The data are independent of $z$, and $u_z=0$ on both $z$ faces selects the plane-strain solution.} Time integration uses backward Euler on $[0,1]$\,s with $\Delta t=5\times10^{-3}$\,s.

	Starting from the unloaded state, $p_h^0=0$ and $\boldsymbol u_h^0=\boldsymbol0$ at $t=0^-$, we impose the analytical plate displacement at positive time levels. Reference profiles use 16 terms of the classical Mandel series~\cite{cheng1988direct,ferronato2010fully} (Appendix~\ref{app:mandel_reference}). \textcolor{blue}{Because the plate settlement is prescribed, the pressure profiles are the principal check of the coupled response.}
\end{revision}

\begin{table}[!htb]
	\centering
	\caption{Test~2: Model parameters and boundary conditions
		\textcolor{blue}{used in this study. The prescribed plate displacement follows the analytical Mandel solution~\cite{cheng1988direct}.}}
	\label{tab:mandel}
	\fbox{
		\resizebox{0.75\textwidth}{!}{
			\begin{tabular}{l l l}
				\multicolumn{3}{c}{\bf Mandel benchmark
				parameters}                                                                                                \\[0.5ex]
				\hline\hline                                                                                               \\[-2ex]
				Parameter                          & Symbol                                                        & Value \\[0.5ex]
				\hline                                                                                                     \\[-1.5ex]
				\multicolumn{3}{l}{\textit{Material
				parameters}}                                                                                               \\[0.5ex]
				Young's modulus                    & $E$
				                                   & $5\times10^5$\,Pa                                                     \\[0.5ex]
				Poisson ratio                      & $\nu$
				                                   & $0.3$                                                                 \\[0.5ex]
				Biot coefficient                   & $\alpha$
				                                   & $1.0$                                                                 \\[0.5ex]
				Biot modulus                       & $M$
				                                   & $8.33\times10^8$\,Pa                                                  \\[0.5ex]
				\rev{Constrained specific storage} & \rev{$c_0=1/M$}
				                                   & \rev{$1.2005\times10^{-9}$\,Pa$^{-1}$}                                \\[0.5ex]
				Permeability                       & $k_{\mathrm{perm}}$
				                                   & $1.5\times10^{-10}$\,m$^2$                                            \\[0.5ex]
				\rev{Dynamic viscosity}            & \rev{$\mu_f$}
				                                   & $10^{-4}$\,Pa$\cdot$s                                                 \\[0.5ex]
				\rev{Hydraulic mobility}           & \rev{$\kappa=k_{\mathrm{perm}}/\mu_f$}
				                                   & \rev{$1.5\times10^{-6}$\,m$^2$/(Pa\,s)}                               \\[0.5ex]
				\rev{Reference compressive stress} & \rev{$\sigma_0$}
				                                   & $10^4$\,Pa                                                            \\[0.5ex]
				\hline                                                                                                     \\[-1.5ex]
				\multicolumn{3}{l}{\textit{Boundary
				conditions}}                                                                                               \\[0.5ex]
				Location                           & Mechanics                                                     & Fluid \\[0.5ex]
				\hline                                                                                                     \\[-1.5ex]
				$x = 0$                            & $u_x = 0$ (symmetry)
				                                   & no-flux                                                               \\[0.5ex]
				$x = a$                            & free
				                                   & $p = 0$ (drained)                                                     \\[0.5ex]
				$y = 0$                            & $u_y = 0$ (symmetry)
				                                   & no-flux                                                               \\[0.5ex]
				$y = b$                            & \rev{$u_y=u_y^{\mathrm{ref}}(b,t)$ (prescribed displacement)}
				                                   & no-flux                                                               \\[0.5ex]
				\pz{$z\in\{0,\,c\}$}   & $u_z = 0$ (roller)
				                                   & no-flux                                                               \\[0.5ex]
				\hline
			\end{tabular}
		}
	}
\end{table}

\begin{figure}[H]
	\centering
	\begin{subfigure}[t]{0.49\linewidth}
		\includegraphics[width=1\linewidth]
		{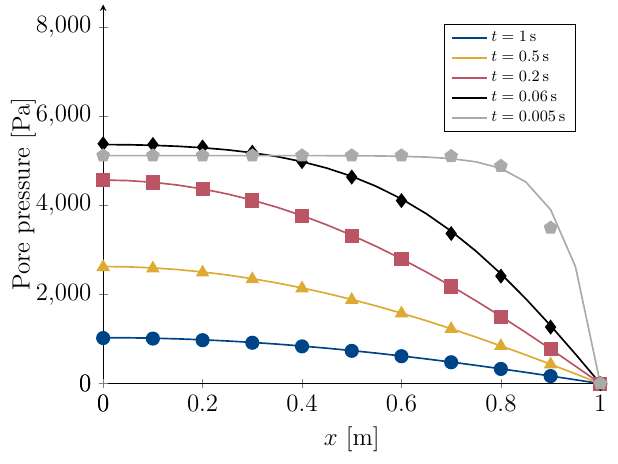}
		\caption{$p(x,t)$ along $x$.}
	\end{subfigure}
	\hfill
	\begin{subfigure}[t]{0.49\linewidth}
		\includegraphics[width=1\linewidth]
		{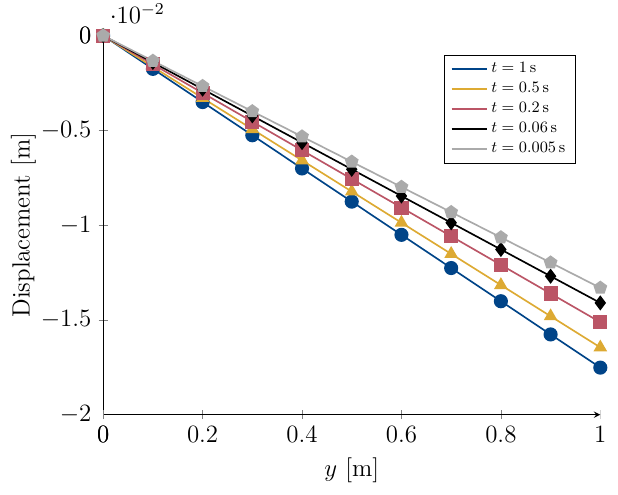}
		\caption{$u_y(y,t)$ along $y$.}
	\end{subfigure}
	\caption{Test~2: Mandel consolidation benchmark.
		(a) Pore pressure profiles $p(x,t)$ at representative times:
		numerical solution (lines) and analytical Mandel series (markers).
		(b) Vertical displacement \rev{$u_y(y,t)$} at the same times. The pressure curves show the
		Mandel--Cryer overshoot; profile errors are given in Table~\ref{tab:mandel_errors}.}
	\label{fig:mandel_results}
\end{figure}

\begin{figure}[H]
	\centering
	\includegraphics{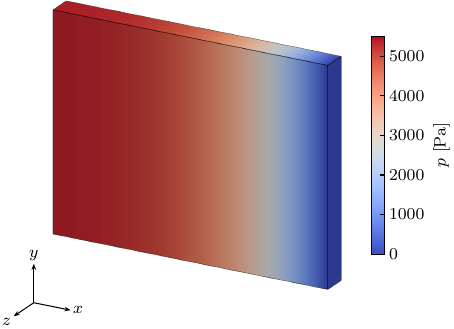}
	\caption{\rev{Test~2: Pore pressure $p$ at $t=0.06$\,s on the deformed quarter domain, with displacements magnified ten times. The pressure decreases from the center $x=0$ to zero at the drained edge $x=a$.}}
	\label{fig:mandel_field}
\end{figure}

\begin{revision}
	Figure~\ref{fig:mandel_results} compares pressure along $x$ at $(y,z)=(0.5,0.05)$\,m and vertical displacement along $y$ at $(x,z)=(1,0.05)$\,m. For Table~\ref{tab:mandel_errors}, the numerical line profiles are interpolated to 101 uniformly spaced reference points $\boldsymbol x_i$ on the corresponding sampling line. For $w\in\{p,u_y\}$ at each reported time, the errors are defined with composite-trapezoidal weights $\omega_i$ by
	\begin{equation}
		E_2(w)=\left(\frac{\sum_i\omega_i|w_h(\boldsymbol x_i)-w^{\mathrm{ref}}(\boldsymbol x_i)|^2}
			{\sum_i\omega_i|w^{\mathrm{ref}}(\boldsymbol x_i)|^2}\right)^{1/2},
		\qquad
		E_\infty(w)=\max_i|w_h(\boldsymbol x_i)-w^{\mathrm{ref}}(\boldsymbol x_i)|.
	\end{equation}

	Table~\ref{tab:mandel_errors} shows that the largest pressure discrepancy occurs at $t=0.005$\,s, when the drainage boundary layer is least resolved. At the reported times from $0.06$ to $1$\,s, $E_2(p)<1\%$. The relative displacement error $E_2(u_y)$ is below $4\times10^{-7}$, consistent with the prescribed top displacement. The coupled solver reproduces the Mandel--Cryer pressure overshoot: in Figure~\ref{fig:mandel_results}a, the computed pressure near the center rises above its early-time value before it decays, as in the analytical solution. \textcolor{blue}{This overshoot is a signature of the two-way coupling between flow and deformation.} Figure~\ref{fig:mandel_field} shows the computed pressure field at $t=0.06$\,s, during this overshoot.
\end{revision}

\begin{revision}
	\begin{table}[H]
		\centering
		\caption{Test~2: Errors between the numerical and analytical Mandel profiles. The relative $E_2$ errors are dimensionless; $E_\infty(p)$ is in Pa and $E_\infty(u_y)$ is in m.}
		\label{tab:mandel_errors}
		\fbox{
			\begin{tabular}{>{\small}c>{\small}c>{\small}c>{\small}c>{\small}c}
				\multicolumn{5}{c}{\small\bf Mandel benchmark errors}                                            \\[0.5ex]
				\hline\hline                                                                                     \\[-2ex]
				$t$ [s] & $E_2(p)$             & $E_\infty(p)$       & $E_2(u_y)$           & $E_\infty(u_y)$    \\[0.5ex]
				\hline                                                                                           \\[-1.5ex]
				$0.005$ & $3.098\times10^{-2}$ & $6.586\times10^{2}$ & $3.682\times10^{-7}$ & $5.0\times10^{-9}$ \\[0.5ex]
				$0.06$  & $6.638\times10^{-3}$ & $5.524\times10^{1}$ & $3.844\times10^{-7}$ & $6.4\times10^{-9}$ \\[0.5ex]
				$0.2$   & $2.147\times10^{-3}$ & $1.192\times10^{1}$ & $3.906\times10^{-7}$ & $7.5\times10^{-9}$ \\[0.5ex]
				$0.5$   & $4.286\times10^{-3}$ & $1.245\times10^{1}$ & $3.201\times10^{-7}$ & $6.0\times10^{-9}$ \\[0.5ex]
				$1.0$   & $7.676\times10^{-3}$ & $8.374$             & $2.882\times10^{-7}$ & $5.5\times10^{-9}$ \\[0.5ex]
				\hline
			\end{tabular}
		}
	\end{table}
\end{revision}

\FloatBarrier

\subsection{\rev{Performance evaluation}}
\label{subsec:performance}
Tests~3 and~4 compare the matrix-free/Chebyshev configuration with an assembled/AMG reference that stores the pressure and mechanics matrices and preconditions them with Trilinos ML smoothed-aggregation AMG~\cite{gee2006ml}. \pz{Within each test, both use the same quadrature and coupling scheme: a single sweep per time step in Test~3 and iterated fixed-stress splitting in Test~4.} \textcolor{blue}{Each uses a preconditioner suited to its implementation: Chebyshev--Jacobi needs neither an assembled matrix nor a mesh hierarchy (Section~\ref{subsec:preconditioner}), and AMG, which needs the assembled matrix, is standard for assembled solvers. The timings therefore compare complete solver configurations rather than isolating the effect of matrix-free evaluation.}

\subsubsection{\rev{Test 3: SIMD and memory performance}}
\label{sec:kernel}
\begin{revision}
	\begingroup\color{black}
	Test~3 examines \textcolor{blue}{two properties} of the cell kernels described in Section~\ref{subsec:matrix_free}: vectorized arithmetic and reduced matrix traffic.

	The tests use the $Q_3$--$Q_2$ manufactured-solution setup of Test~1 on its $h=1/16$ mesh, with 35,937 pressure and 352,947 displacement degrees of freedom and $\Delta t=0.05$ over $[0,1]$. Runs use one MPI rank pinned to an Intel Core i7--8700 core. Both configurations perform one pressure and one mechanics solve per time step, with matching final $L^2$ errors to the reported precision.
	\endgroup
\end{revision}

\begin{figure}[H]
	\centering
	\begin{subfigure}[b]{0.365\linewidth}
		\centering
		\includegraphics{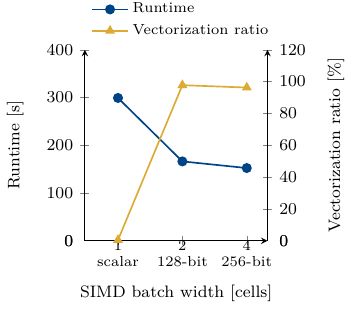}
		\caption{SIMD batch width.}
	\end{subfigure}
	\hfill
	\begin{subfigure}[b]{0.305\linewidth}
		\centering
		\includegraphics{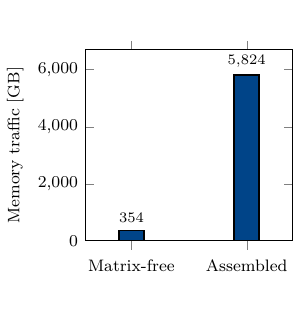}
		\caption{Memory traffic.}
	\end{subfigure}
	\hfill
	\begin{subfigure}[b]{0.29\linewidth}
		\centering
		\includegraphics{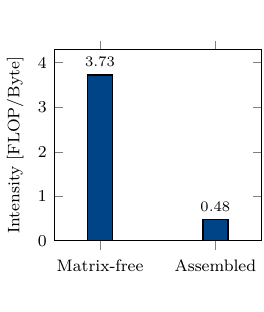}
		\caption{Arithmetic intensity.}
	\end{subfigure}
	\caption{\rev{Test~3: (a) Runtime and vectorization ratio as functions of SIMD batch width. (b) Memory traffic and (c) arithmetic intensity of the matrix-free/Chebyshev and assembled/AMG configurations.}}
	\label{fig:kernel_perf}
\end{figure}

\begin{revision}
	\begingroup\color{black}
	Separate \texttt{deal.II} builds process one (scalar), two (128-bit), or four (256-bit AVX2) cells per \textcolor{blue}{SIMD batch~\cite{krzikalla2025explicit,trotter2022memory,bergbauer2025high}}. \textcolor{blue}{Figure~\ref{fig:kernel_perf}a shows that the runtime decreases with batch width. In both vectorized builds, the ratio of packed to total floating-point events (the vectorization ratio of Figure~\ref{fig:kernel_perf}a) exceeds $90\%$.} \textcolor{blue}{The metric uses counts of packed floating-point events regardless of how many SIMD lanes are active in each event.}
	\endgroup
\end{revision}

\begin{revision}
	\begingroup\color{black}
	\textcolor{blue}{Peak memory was 390\,MB for matrix-free/Chebyshev and 2,766\,MB for assembled/AMG (Table~\ref{tab:matched_comparison}). The assembled run transferred data at a higher average rate (4.68 versus 2.33\,GB/s) and moved about 16 times as much data overall.}
	\endgroup
\end{revision}

\begin{table}[H]
	\caption{\rev{Test~3: Matched single-core comparison of matrix-free/Chebyshev
			and assembled/AMG at equal accuracy.}}
	\label{tab:matched_comparison}
	\centering
	\small
	\renewcommand{\arraystretch}{1.12}
	\fbox{
		\begin{tabular}{lrr}
			\hline\hline
			Quantity                                      & Matrix-free/Chebyshev & Assembled/AMG \\
			\hline
			\multicolumn{3}{l}{\textbf{Runtime and solver work}} \\
			Total runtime [s]                             & 152.3                & 1,243.5 \\
			Speedup relative to assembled/AMG             & $8.2\times$          & $1.0\times$ \\
			System matrix assembly [s]                    & 0                    & 162.7 \\
			Preconditioner construction [s]               & 32.9                 & 164.3 \\
			Linear solves [s]                             & 112.4                & 908.3 \\
			GMRES iterations (40 solves)                  & 360                  & 1,352 \\
			\hline
			\multicolumn{3}{l}{\textbf{Memory and hardware counters}} \\
			Peak memory [MB]                              & 390                  & 2,766 \\
			Total memory traffic [GB]                     & 354                  & 5,824 \\
			Average memory traffic rate [GB/s]             & 2.33                 & 4.68 \\
			Floating-point operations                     & $1.32\times10^{12}$  & $2.79\times10^{12}$ \\
			Floating-point rate [MFLOP/s]                  & 8,670                & 2,243 \\
			Arithmetic intensity [FLOP/byte]              & 3.73                 & 0.48 \\
			Vectorization ratio [\%]                      & 96.3                 & 10.2 \\
			Average cycles per retired instruction        & 0.493                & 0.572 \\
			\hline
		\end{tabular}
	}
\end{table}

\begin{revision}
	\begingroup\color{black}
	\textcolor{blue}{The arithmetic intensity $N_{\mathrm{FLOP}}/N_{\mathrm{byte}}$, with floating-point operations $N_{\mathrm{FLOP}}$ and memory traffic $N_{\mathrm{byte}}$ measured over the same profiled region, is $7.8$ times as high for matrix-free/Chebyshev as for assembled/AMG. Matrix-free/Chebyshev performs fewer FLOPs over the full run, and its memory traffic decreases by a larger factor (Table~\ref{tab:matched_comparison}, Figure~\ref{fig:kernel_perf}b--c). The lower FLOP count is consistent with the smaller number of GMRES iterations, and differences in preconditioner work may also contribute.}
	\endgroup
\end{revision}

\begin{revision}
	\begingroup\color{black}
	Table~\ref{tab:matched_comparison} shows that the matrix-free/Chebyshev configuration is $8.2$ times faster overall than the assembled/AMG configuration, including assembly, preconditioner construction, eigenvalue estimation, diagonal construction\textcolor{blue}{, and all 40 linear solves}. \textcolor{blue}{The timing breakdown shows that the matrix-free/Chebyshev run avoids matrix assembly, spends less time constructing the preconditioners, and needs 3.8 times fewer GMRES iterations.} \textcolor{blue}{On a single core, the matrix-free kernels therefore vectorize well and need far less memory and memory traffic than the assembled configuration. The $8.2$ times speedup combines this with cheaper setup and fewer iterations, so it reflects both the matrix-free evaluation and the choice of preconditioner.}
	\endgroup
\end{revision}

\FloatBarrier

\subsubsection{\rev{Test 4: Parallel scalability}}
\label{sec:scaling}
\begin{figure}[H]
	\centering
	\includegraphics[width=0.33\linewidth]{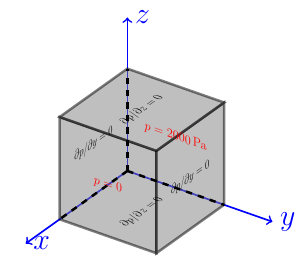}
	\caption{\rev{Test~4: Boundary conditions for the pressure-driven linear Biot slab. Inlet pressure
			$p_{\mathrm{in}} = 2000\,\mathrm{Pa}$ is
			imposed on $x = 0$, zero pressure on $x = 1$,
			and no-flux conditions on all lateral faces.
			Roller constraints are applied on three faces
			to prevent rigid-body motion.}}
	\label{fig:slab_bc}
\end{figure}

\begin{figure}[H]
	\centering
	\begin{subfigure}[b]{0.49\linewidth}
		\centering
		\includegraphics{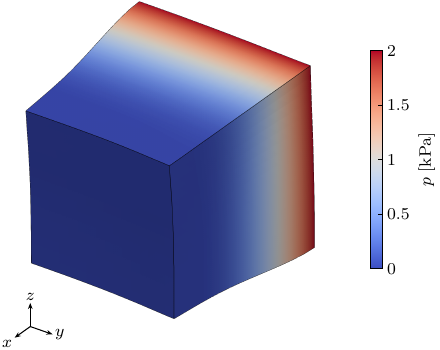}
		\caption{Pore pressure.}
	\end{subfigure}
	\hfill
	\begin{subfigure}[b]{0.49\linewidth}
		\centering
		\includegraphics{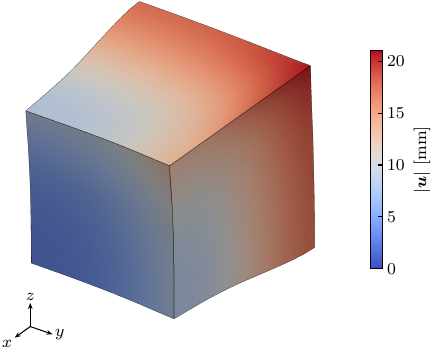}
		\caption{Displacement magnitude.}
	\end{subfigure}
	\caption{\rev{Test~4: (a) Pore pressure $p$ and (b) displacement magnitude $|\boldsymbol u|$ at the final time $t=0.2$\,s on the deformed slab, with displacements magnified ten times;} \pz{computed on a $16^3$-cell mesh with the Test~4 settings.}}
	\label{fig:slab_solution}
\end{figure}

\begin{revision}
	\begingroup
	\textcolor{blue}{Test~4 measures strong and weak scaling on the pressure-driven Biot slab of Figure~\ref{fig:slab_bc}, with $Q_4$ displacement and $Q_2$ pressure elements.} \textcolor{blue}{We chose this pair to increase the tensor-product work per cell, the high-order regime for which matrix-free evaluation is designed. Both configurations solve the same system, although the matrix-free advantage is expected to be smaller at lower polynomial degree. \pz{For this pair, the three-point flow rule does not integrate the degree-six coupling integrand exactly,} \textcolor{blue}{so the coupling actions are not algebraic transposes (Section~\ref{subsec:sweep}) and Proposition~\ref{prop:fixed_stress}, which assumes the same coupling bilinear form, does not cover this test.} Displacement accounts for about $96\%$ of the physical unknowns, and the mechanics solve takes most of the time in the matrix-free strong scaling runs (Table~\ref{tab:timing_breakdown}).} The domain is $\Omega=(0,1)^3$, with $E=3\times10^4$\,Pa, $\nu=0.3$, $c_0=0$, and $\kappa=10^{-5}$\,m$^2$/(Pa\,s). Backward Euler uses $\Delta t=10^{-2}$\,s over $20$ time steps\textcolor{blue}{, starting from zero initial conditions, with the constant inlet pressure imposed from the first step}. \textcolor{blue}{Roller conditions} $u_x=0$ on $x=0$, $u_y=0$ on $y=0$, and $u_z=0$ on $z=0$ \textcolor{blue}{eliminate rigid-body modes, and all other mechanical boundary components are traction-free.} Figure~\ref{fig:slab_bc} specifies the pressure and no-flux conditions, and Figure~\ref{fig:slab_solution} shows the pressure and displacement at the final time.
	\endgroup

	Runs used the MOX \textcolor{blue}{Kami} cluster at Politecnico di Milano, with two 24-core AMD EPYC 7413 processors and 251~GB per node, connected by Ethernet. We used one MPI rank per physical core and one thread per rank, with default core pinning, GCC 14.2.0 and Intel MPI 2021.18. The reported $T_{\mathrm{avg}}$ is the mean wall-clock time per time step, averaged over steps 10--18 and two repetitions for both scaling studies. It includes subproblem setup, preconditioner construction and linear solves. \textcolor{blue}{Repeated matrix-free strong scaling runs differed by at most 2.2\% in total wall-clock time over all 20 time steps; Table~\ref{tab:timing_breakdown} gives the time breakdown.}
\end{revision}

\paragraph{\rev{Strong scaling}} \label{subsubsec:strong_scaling}
\begin{revision}
	\begingroup\color{black}
	The uniform $64^3$ mesh ($h=1/64$) has $50{,}923{,}779$ displacement and $2{,}146{,}689$ pressure degrees of freedom, for a total of $53{,}070{,}468$ physical degrees of freedom before elimination of boundary values. Matrix-free/Chebyshev runs span 96--1,152 cores (2--24 nodes), \textcolor{blue}{whereas assembled/AMG runs start at 192 cores because the assembled/AMG configuration exceeds the aggregate memory available on two nodes.} \textcolor{blue}{All runs needed eight fixed-stress sweeps per step in steps $10$--$18$.} Matrix-free speedup and efficiency are measured relative to the 96-core run.
	\endgroup
\end{revision}

\begin{figure}[H]
	\centering
	\includegraphics[width=0.45\linewidth]{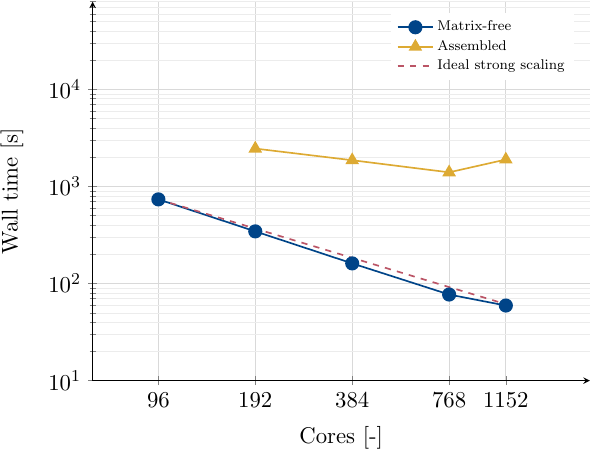}
	\caption{\rev{Test~4: Strong scaling of the matrix-free/Chebyshev and assembled/AMG configurations
	on the MOX Kami cluster. Average wall-clock time per time step is
	shown as a function of core count for a problem with
	$53{,}070{,}468$ physical degrees of freedom. The
	dashed line indicates ideal linear scaling.}}
	\label{fig:strong_scaling}
\end{figure}
\begin{revision}
	\begingroup\color{black}
	Figure~\ref{fig:strong_scaling} and Table~\ref{tab:scaling} show that the matrix-free time decreases from 735\,s on 96 cores to 59.3\,s on 1,152 cores, giving a speedup of 12.4 and 103\% efficiency. \textcolor{blue}{Efficiency peaks at 119\% on 768 cores. The superlinear speedup} \textcolor{red}{may be associated with improved cache utilization as the per-core working set decreases.} The assembled time decreases until 768 cores but rises from 1396 to 1891\,s at 1,152 cores, where it is $1891/59.3=31.9$ times the matrix-free time. \textcolor{blue}{Over this range, the matrix-free configuration keeps its parallel efficiency, whereas the assembled/AMG configuration stops scaling beyond 768 cores.}
	\endgroup
\end{revision}

\begin{table}[H]
	\centering
	\small
	\caption{Test~4: Strong scaling results for the matrix-free/Chebyshev
		and assembled/AMG configurations. Matrix-free speedup and
		efficiency are computed relative to the 96-core run; assembled
		values are relative to the 192-core run. Speedups and efficiencies use
		unrounded mean times.}
	\label{tab:scaling}
	\fbox{
		\begin{tabular}{r@{\hspace{0.9em}}r@{\hspace{0.9em}}r@{\hspace{0.9em}}r@{\hspace{1.2em}}r@{\hspace{0.9em}}r@{\hspace{0.9em}}r}
			\multicolumn{7}{c}{\bf Strong scaling results}                                                                                                              \\[0.5ex]
			\hline\hline                                                                                                                                                \\[-2ex]
			      & \multicolumn{3}{c}{\bf Matrix-free} & \multicolumn{3}{c}{\bf Assembled}                                                                             \\[0.5ex]
			Cores & $T_{\mathrm{avg}}$ [s]              & Speedup                           & Efficiency & $T_{\mathrm{avg}}$ [s] & Speedup            & Efficiency     \\[0.5ex]
			\hline                                                                                                                                                      \\[-1.5ex]
			96    & 735                                 & $1.00\times$                      & $100\%$    & —                      & —                  & —              \\[0.5ex]
			192   & \rev{344}                           & \rev{$2.14\times$}                & $107\%$    & 2451                   & $1.00\times$       & $100\%$        \\[0.5ex]
			384   & 161                                 & $4.56\times$                      & $114\%$    & 1860                   & $1.32\times$       & $65.9\%$       \\[0.5ex]
			768   & 77.0                                & $9.55\times$                      & $119\%$    & 1396                   & $1.76\times$       & $43.9\%$       \\[0.5ex]
			1152  & 59.3                                & $12.4\times$                      & $103\%$    & \rev{1891}             & \rev{$1.30\times$} & \rev{$21.6\%$} \\[0.5ex]
			\hline
		\end{tabular}
	}
\end{table}

\paragraph{\rev{Weak scaling}}

\begin{revision}
	Weak scaling increases the mesh from $16^3$ to $32^3$ and $64^3$ cells ($h=1/16$, $1/32$, $1/64$) while increasing the core count from 12 to 96 and 768, \textcolor{blue}{keeping about 70,000 degrees of freedom per core (Table~\ref{tab:weak_scaling}).}
\end{revision}

\begin{table}[H]
	\centering
	\small
	\caption{Test~4: Weak scaling results for the matrix-free/Chebyshev configuration.
		Efficiency is computed relative to the 12-core run. \rev{The iteration column is the number of mechanics GMRES iterations in the final fixed-stress sweep, averaged over steps 10--18.}}
	\label{tab:weak_scaling}
	\fbox{
		\begin{tabular}{l l l l l l}
			\multicolumn{6}{c}{\bf Weak scaling results}                                                            \\[0.5ex]
			\hline\hline                                                                                            \\[-2ex]
			Cores & DoFs                 & DoFs/core      & $T_{\mathrm{avg}}$ [s] & Mech.\ GMRES its. & Efficiency \\[0.5ex]
			\hline                                                                                                  \\[-1.5ex]
			12    & \rev{859{,}812}      & \rev{71{,}651} & 23.8                   & 13                & $100\%$    \\[0.5ex]
			96    & \rev{6{,}714{,}692}  & \rev{69{,}945} & 45.2                   & 16                & $52.5\%$   \\[0.5ex]
			768   & \rev{53{,}070{,}468} & \rev{69{,}102} & 77.0                   & 21                & $30.8\%$   \\[0.5ex]
			\hline
		\end{tabular}
	}
\end{table}
\FloatBarrier

\begin{revision}
	Table~\ref{tab:weak_scaling} shows that the average time per step increases from 23.8\,s to 77.0\,s, giving 30.8\% weak scaling efficiency at 768 cores. The number of final-sweep mechanics GMRES iterations increases from 13 to 21 under refinement, \textcolor{blue}{consistent with mesh-dependent convergence of the single-level preconditioner} (Section~\ref{subsec:preconditioner}). \textcolor{blue}{Communication and coupling iterations may also contribute.} \textcolor{blue}{Improving weak scaling therefore requires a preconditioner whose iteration counts do not grow under refinement, such as matrix-free geometric multigrid.}
\end{revision}

\section{\textcolor{red}{Conclusions}}
\label{sec:conclusion}
\textcolor{red}{We developed a matrix-free implementation of iterated fixed-stress splitting for the linear Biot system in \lifex{}, in which no global matrix is assembled for the operators or preconditioners. The volumetric strain increment is evaluated at pressure quadrature points, the operators use SIMD-vectorized tensor-product kernels, and both subproblems use Chebyshev--Jacobi preconditioning.}

\textcolor{red}{Verification using manufactured solutions showed the expected spatial and temporal convergence rates. In the Mandel benchmark, with the analytical plate settlement prescribed as boundary data, the computed pressure profiles reproduced the Mandel--Cryer effect.}

\textcolor{red}{In the single-core benchmark,} \pz{which uses one pressure solve and one mechanics solve per time step,} \textcolor{red}{the matrix-free/Chebyshev configuration was 8.2 times faster than the assembled/AMG configuration and generated} \textcolor{blue}{one sixteenth} \textcolor{red}{of its memory traffic, with a $7.8$-fold increase in arithmetic intensity. This speedup reflects the combined effects of matrix-free operator evaluation and the different preconditioners employed. For 53.1 million degrees of freedom, parallel efficiency at 1,152 cores was 103\% for matrix-free/Chebyshev relative to 96 cores and 21.6\% for assembled/AMG relative to 192 cores. Weak-scaling efficiency decreased to $30.8\%$ at 768 cores, partly because the mechanics iteration count of the single-level Chebyshev preconditioner increased under refinement.}

\textcolor{red}{Future work will investigate multigrid preconditioning to reduce the mesh dependence of the subproblem iteration counts and apply the solver to more realistic poroelasticity problems, including models of myocardial perfusion.}

\section*{\rev{Data availability}}
\begin{revision}
	The data that support the findings of this study are available from the corresponding author upon reasonable request.
\end{revision}

\section*{\rev{Acknowledgements}}
\begin{revision}
	\textcolor{blue}{Junxiang Wang, Michele Bucelli, Paolo Zunino, Luca Formaggia, and Luca Ded\`e acknowledge the support of the HORIZON-EUROHPC-JU-2023-COE-03 project \textbf{dealiiX} ``an Exascale Framework for Digital Twins of the Human Body'' (no.~101172493); 10.2024--12.2026. The simulations discussed in this work were, in part, performed on the HPC Cluster of the Department of Mathematics of Politecnico di Milano which was funded by MUR grant Dipartimento di Eccellenza 2023--2027. The authors are members of the INdAM group GNCS ``Gruppo Nazionale per il Calcolo Scientifico'' (National Group for Scientific Computing). The present research is part of the activities of the \emph{Dipartimento di Eccellenza} 2023--2027, Department of Mathematics, Politecnico di Milano, funded by the Italian Ministry of University and Research.}
\end{revision}

\section*{\rev{Declaration of competing interest}}
\textcolor{blue}{The authors declare that they have no known competing financial interests or personal relationships that could have appeared to influence the work reported in this paper.}

\section*{\rev{Declaration of generative AI and AI-assisted technologies in the writing process}}
\textcolor{red}{During the preparation of this work, the authors used Claude (Anthropic) to assist with language editing, text restructuring and formatting suggestions, as well as with the writing of post-processing scripts for the analysis of the results. After using this tool, the authors reviewed, verified, and edited the content and the code as needed, and take full responsibility for the content of the published article.}

\appendix

\section{\rev{Solver settings}}
\label{app:mms_solver}
\begin{revision}
	\begingroup\color{black}
	Table~\ref{tab:solver_controls} lists the solver settings. Residual tolerances use the Euclidean norm, with relative reduction measured from the initial residual. \textcolor{blue}{A subproblem solve is skipped, without calling GMRES, if the initial residual already satisfies the pre-GMRES check.}

	\begin{table}[!hbt]
		\color{black}
		\caption{\textcolor{black}{Solver controls. Test~3 performs one pressure and one mechanics solve per time step. Where Test~4 has two values, the first applies to pressure and the second to mechanics. A dash denotes an inactive criterion.}}
		\label{tab:solver_controls}
		\centering
		\fbox{
			\setlength{\tabcolsep}{4pt}
			\begin{tabular}{>{\small}l>{\small}l>{\small}l>{\small}l>{\small}l}
				                                              & Test~1                                           & Test~2                                   & Test~3           & Test~4                                   \\[0.5ex]
				\hline                                                                                                                                                                                                                            \\[-1.5ex]
				Fixed-stress tol.\ / max.\ sweeps             & $10^{-8}$ / 15                                   & $10^{-6}$ / 20                           & ---                                      & $10^{-6}$ / 10                           \\
				\textcolor{blue}{Pre-GMRES check abs.\ / rel.\ tolerance}               & \multicolumn{4}{c}{\small $10^{-8}$ / $10^{-8}$}                                                                                                                                  \\
				\textcolor{blue}{GMRES abs.\ / rel.\ tolerance} & \textcolor{blue}{$10^{-10}$ / $10^{-8}$}               & \textcolor{blue}{$10^{-12}$ / $10^{-8}$}  & \textcolor{blue}{$10^{-10}$ / ---} & \textcolor{blue}{$10^{-10}$ / ---}      \\
				Chebyshev degree                              & 1                                                & 1                                        & automatic                                & automatic                                \\
				Smoothing range $\varepsilon$                 & 0.1                                              & 0.1                                      & 0.1                                      & 0.3 / 0.5                                \\
				Lanczos/CG steps                              & 8                                                & 8                                        & 8                                        & 8 / 30                                   \\
				\hline
			\end{tabular}
		}
	\end{table}

	\textcolor{blue}{Table~\ref{tab:timing_breakdown} splits the wall-clock time of the Test~4 strong scaling runs into preconditioner setup and linear solves, using the \texttt{deal.II} timers over all 20 time steps. The mechanics solve dominates at every core count. The untimed remainder, which includes communication outside the solvers, grows from 0.9\% to 10.7\% of the runtime.}

	\begin{table}[!hbt]
		\caption{Test~4 matrix-free strong scaling: share of the total wall-clock time spent in preconditioner setup and linear solves (first repetition), and the difference in total wall-clock time over all 20 time steps between the two repetitions.}
		\label{tab:timing_breakdown}
		\centering
		\fbox{
			\setlength{\tabcolsep}{4pt}
			\begin{tabular}{>{\small}r>{\small}r>{\small}r>{\small}r>{\small}r>{\small}r>{\small}r}
				Cores & Mech.\ setup & Mech.\ solve & Flow setup & Flow solve & Other  & Rep.\ diff. \\[0.5ex]
				\hline                                                                               \\[-1.5ex]
				96    & 3.5\%        & 92.9\%       & 0.7\%      & 2.0\%      & 0.9\%  & 0.4\%       \\
				192   & 3.7\%        & 92.2\%       & 0.7\%      & 2.0\%      & 1.4\%  & 0.3\%       \\
				384   & 4.0\%        & 89.8\%       & 0.8\%      & 2.1\%      & 3.3\%  & 0.2\%       \\
				768   & 3.9\%        & 84.7\%       & 0.6\%      & 2.3\%      & 8.5\%  & 0.4\%       \\
				1152  & 3.2\%        & 83.2\%       & 0.5\%      & 2.4\%      & 10.7\% & 2.2\%       \\
				\hline
			\end{tabular}
		}
	\end{table}

	\paragraph{Chebyshev setup}
	The inverse diagonal is accumulated from cell contributions, with constrained entries set to one. For an interval $[\Lambda_-,\Lambda_+]$ with $0<\Lambda_-<\Lambda_+$, and the Chebyshev polynomial $T_m$ of the first kind, the residual and approximate-inverse polynomials of Section~\ref{subsec:preconditioner} are~\cite{saad2003iterative,adams2003parallel}
	\begin{equation}\label{eq:chebyshev_polynomial}
		r_m(\theta)=\frac{T_m\bigl((\Lambda_++\Lambda_--2\theta)/(\Lambda_+-\Lambda_-)\bigr)}{T_m\bigl((\Lambda_++\Lambda_-)/(\Lambda_+-\Lambda_-)\bigr)},
		\qquad
		\pi_{m-1}(\theta)=\frac{1-r_m(\theta)}{\theta},
	\end{equation}
	where the quotient is a polynomial of degree $m-1$ because $r_m(0)=1$. The error propagator is $\boldsymbol I-\boldsymbol P_{\mathrm{Cheb}}^{-1}\boldsymbol A=r_m(\boldsymbol D^{-1}\boldsymbol A)$; if the interval encloses the spectrum of $\boldsymbol D^{-1}\boldsymbol A$, its reduction factor in the $\boldsymbol D$-norm is at most $1/T_m\bigl((\varrho+1)/(\varrho-1)\bigr)$ with $\varrho=\Lambda_+/\Lambda_-$, which approaches one as $\varrho$ grows. The recurrence uses $m-1$ operator actions per application, and degree one reduces to a damped Jacobi action with weight $2/(\Lambda_-+\Lambda_+)$.

	On its first application, the preconditioner runs the Lanczos/CG steps of Table~\ref{tab:solver_controls} to estimate the extreme eigenvalues of $\boldsymbol D^{-1}\boldsymbol A$, multiplies the upper estimate by a factor $1.2$, and sets $\Lambda_-=\min\{0.9\Lambda_+,\Lambda_{\min}^{\mathrm{Ritz}}\}$ for the smoothing ranges $\varepsilon<1$ used here; these estimates do not guarantee spectral enclosure. The automatic degree is the smallest positive integer $m$ with $1/T_m((\varrho+1)/(\varrho-1))<\varepsilon$, that is,
	\begin{equation}\label{eq:chebyshev_degree}
		m>\frac{\operatorname{arcosh}(1/\varepsilon)}{\operatorname{arcosh}((\varrho+1)/(\varrho-1))}.
	\end{equation}
	For mechanics on shape-regular, quasi-uniform meshes, the condition number of the diagonally scaled operator grows as $\mathcal O(h^{-2})$~\cite{elman2014finite}; if $\varrho$ grows likewise, the automatic degree grows as $\mathcal O(h^{-1})$. The selected degrees were not recorded.

	\paragraph{Assembled reference}
	The reference uses Trilinos ML smoothed-aggregation AMG through \texttt{deal.II}~\cite{gee2006ml}, with one V-cycle for pressure and two for mechanics, two Chebyshev smoothing sweeps, aggregation threshold $10^{-4}$, and a direct KLU coarse solve. The three componentwise translations are supplied as mechanics near-null-space vectors. The higher-order-element option is disabled. Both configurations evaluate coupling terms in the right-hand-side kernels; neither assembles the coupled system or separate coupling matrices, and both rebuild their preconditioners before every subproblem solve.

	\paragraph{Essential boundary conditions}
	{ For either field, let $\boldsymbol A_h$ and $\boldsymbol b_h$ denote the algebraic operator and load before constraint elimination, $\boldsymbol\ell$ the lifting vector supported on constrained entries, and $\boldsymbol E$ the diagonal projector onto free degrees of freedom. The correction solves $\boldsymbol A_c\boldsymbol x_c=\boldsymbol b_c$, with
		\begin{equation}\label{eq:constrained_operator}
			\boldsymbol A_c=\boldsymbol E\boldsymbol A_h\boldsymbol E+(\boldsymbol I-\boldsymbol E),
			\qquad
			\boldsymbol b_c=\boldsymbol E(\boldsymbol b_h-\boldsymbol A_h\boldsymbol\ell).
		\end{equation}
		The full coefficient vector is $\boldsymbol x_c+\boldsymbol\ell$.}

	\endgroup
\end{revision}

\section{\rev{Profiling setup}}
\label{app:simd_config}

\begin{revision}
	The measurements of Section~\ref{sec:kernel} were run on an Intel Core i7--8700
	workstation (six cores, AVX2 without AVX--512, 12\,MiB L3 cache, 32\,GB memory)
	under Ubuntu 24.04; the core ran at 4.4--4.6\,GHz under load. The toolchain
	comprised GCC 11.2.0, CMake 3.28.3, Open MPI 4.1.2, Trilinos 15.0,
	\texttt{deal.II} 9.8.0--pre, \lifex{} 2.1.0 in release mode, and LIKWID 5.5.1.

	\begingroup\color{black}
	\texttt{deal.II} fixes the width of its SIMD type \texttt{VectorizedArray} when it is
	configured; each SIMD level therefore requires its own \texttt{deal.II} build, and
	\lifex{} is built against each. All three \texttt{deal.II} builds were configured
	with
	\begin{lstlisting}
-DCMAKE_CXX_FLAGS="-O3 -march=native"
-DDEAL_II_ALLOW_PLATFORM_INTROSPECTION=OFF
-DDEAL_II_HAVE_OPENMP_SIMD=ON
\end{lstlisting}
	and the width was selected with
	\begin{itemize}
\small
		\item scalar: \texttt{-DDEAL\_II\_HAVE\_SSE2=OFF} \texttt{-DDEAL\_II\_HAVE\_AVX=OFF} \texttt{-DDEAL\_II\_HAVE\_AVX512=OFF}
		\item 128-bit: \texttt{-DDEAL\_II\_HAVE\_SSE2=ON} \texttt{-DDEAL\_II\_HAVE\_AVX=OFF} \texttt{-DDEAL\_II\_HAVE\_AVX512=OFF}
		\item 256-bit: \texttt{-DDEAL\_II\_HAVE\_SSE2=ON} \texttt{-DDEAL\_II\_HAVE\_AVX=ON} \texttt{-DDEAL\_II\_HAVE\_AVX512=OFF}
	\end{itemize}
	The width actually obtained is reported by
	\texttt{DEAL\_II\_VECTORIZATION\_WIDTH\_IN\_BITS} in the generated
	\texttt{config.h}: $0$, $128$ and $256$, respectively; for 256-bit, \texttt{deal.II}'s default auto-detected configuration gives the same flags and width. All \lifex{}
	builds were compiled with \texttt{-O2 -funroll-loops -funroll-all-loops
		-fopenmp-simd -msse4.1 -march=native}.

	\endgroup

	\textcolor{blue}{Each profiling case was run once, using one MPI rank on one core with one thread; per-step times varied by less than 2\% within each run.} Hardware counters were
	collected over the whole process with
	\begin{lstlisting}
likwid-perfctr -C 0 -g MEM_DP ./lifex_example_mf_poromechanics -f <parameter file>
\end{lstlisting}
	where \texttt{-C 0} pins the process to core 0 and the \texttt{MEM\_DP} group
	records scalar, 128-bit and 256-bit packed double-precision arithmetic
	event counts and the read and write traffic of the memory controller. Fused multiply-add instructions contribute two counts to the corresponding arithmetic event. From the
	event counts $N_{\mathrm{scalar}}$, $N_{128}$ and $N_{256}$ we report
	\begin{equation}\label{eq:vec_ratio}
		R_{\mathrm{vec}} = 100\,\frac{N_{128}+N_{256}}{N_{128}+N_{256}+N_{\mathrm{scalar}}}\,\%,
		\qquad
		N_{\mathrm{FLOP}} = N_{\mathrm{scalar}}+2N_{128}+4N_{256},
	\end{equation}
	and the traffic as $64$\,bytes times the sum of the memory-controller read and
	write counts.
\end{revision}

\section{\rev{Supplementary fixed-stress estimate and proof}}
\label{app:fixed_stress_theory}
\begin{revision}
	\begingroup
	\textit{Bound for $S\ge S_{\mathrm{phys}}$.} Since $|\boldsymbol\varepsilon(\boldsymbol v)|^2\ge(\nabla\!\cdot\boldsymbol v)^2/3$, $a_u(\boldsymbol v_h,\boldsymbol v_h)\ge K_{\mathrm{dr}}\|\nabla\!\cdot\boldsymbol v_h\|_{L^2(\Omega)}^2$. The Cauchy--Schwarz inequality then gives $\boldsymbol 0\preceq\boldsymbol C_p\preceq S_{\mathrm{phys}}\boldsymbol M_p$, so $S\boldsymbol M_p-\boldsymbol C_p\succeq\boldsymbol 0$ for $S\ge S_{\mathrm{phys}}$; since $\boldsymbol H_p$ is symmetric positive definite, the error propagator in~\eqref{eq:fixed_stress_error_propagation} then has eigenvalues in $[0,1)$. This simple bound is independent of Proposition~\ref{prop:fixed_stress}, which relaxes it to $S\ge S_{\mathrm{phys}}/2$.

	Under the assumptions of Proposition~\ref{prop:fixed_stress}, a sharper estimate~\cite{storvik2019optimization} is available if the chosen spaces and displacement boundary conditions admit a discrete divergence-lifting constant $\beta_{\mathrm{div}}>0$ satisfying
	\begin{equation}\label{eq:divergence_lifting}
		\sup_{\boldsymbol v_h\in\boldsymbol V_{0,h}\setminus\{\boldsymbol0\}}
		\frac{(q_h,\nabla\!\cdot\boldsymbol v_h)_\Omega^2}{a_u(\boldsymbol v_h,\boldsymbol v_h)}
		\ge \frac{1}{\beta_{\mathrm{div}}}\|q_h\|_{L^2(\Omega)}^2
		\qquad\forall q_h\in Q_{0,h}.
	\end{equation}
	If $S\ge\alpha^2/(\vartheta K_{\mathrm{dr}})$ for some $0<\vartheta\le2$, then, for $k\ge1$,
	\begin{equation}\label{eq:fixed_stress_contraction}
		\|e_p^{n,k+1}\|_{L^2(\Omega)}^2
		\le
		\frac{S}{S+2c_0+2\Delta t\,\kappa_0/C_\Omega^2+(2-\vartheta)\alpha^2/\beta_{\mathrm{div}}}\,
		\|e_p^{n,k}\|_{L^2(\Omega)}^2 .
	\end{equation}
	The case $\vartheta=2$ gives~\eqref{eq:fixed_stress_contraction_basic} without requiring~\eqref{eq:divergence_lifting}. The following proof separates that case from the additional lifting argument.

	\begin{proof}
		Write $e=e_p^{n,k+1}$, $e'=e_p^{n,k}$, and $\boldsymbol w=\boldsymbol u_h^{n,k}-\pz{\boldsymbol u_{h,\star}^n}$. \pz{The iterates and the exact step solution use the same incoming fields and share the liftings at $t^n$.} Thus $e,e'\in Q_{0,h}$ and $\boldsymbol w\in\boldsymbol V_{0,h}$. Subtracting~\eqref{eq:discrete_flow}, with $S(\pz{p_{h,\star}^n}-p_h^{n-1},q_h)_\Omega/\Delta t$ added to both sides, from~\eqref{eq:stabilized_flow}, and~\eqref{eq:discrete_momentum} from~\eqref{eq:fixed_stress_mechanics} at sweep $k$, gives for all $(\boldsymbol v_h,q_h)\in\boldsymbol V_{0,h}\times Q_{0,h}$
		\begin{subequations}\label{eq:proof_error_system}
			\begin{align}
				(c_0+S)(e,q_h)_\Omega+\Delta t\,a_p(e,q_h) & =(Se'-\alpha\nabla\!\cdot\boldsymbol w,q_h)_\Omega, \label{eq:proof_flow} \\
				a_u(\boldsymbol w,\boldsymbol v_h)         & =\alpha(e',\nabla\!\cdot\boldsymbol v_h)_\Omega. \label{eq:proof_mech}
			\end{align}
		\end{subequations}
		Here $k\ge1$ ensures that $\boldsymbol u_h^{n,k}$ is in equilibrium with $p_h^{n,k}$. Take $q_h=e$ in~\eqref{eq:proof_flow}, use $a_p(e,e)\ge\kappa_0C_\Omega^{-2}\|e\|^2$ and Young's inequality on the right-hand side:
		\begin{equation*}
			\left(c_0+\frac S2+\frac{\Delta t\,\kappa_0}{C_\Omega^2}\right)\|e\|^2\le\frac1{2S}\|Se'-\alpha\nabla\!\cdot\boldsymbol w\|^2
			=\frac1{2S}\Bigl(S^2\|e'\|^2-2S\alpha(e',\nabla\!\cdot\boldsymbol w)_\Omega+\alpha^2\|\nabla\!\cdot\boldsymbol w\|^2\Bigr),
		\end{equation*}
		where all norms are $L^2(\Omega)$ norms. By~\eqref{eq:proof_mech} with $\boldsymbol v_h=\boldsymbol w$, $\alpha(e',\nabla\!\cdot\boldsymbol w)_\Omega=a_u(\boldsymbol w,\boldsymbol w)$. For $\vartheta=2$ under~\eqref{eq:fixed_stress_sufficient}, or any admissible $\vartheta$ in the sharper estimate, $\alpha^2\|\nabla\!\cdot\boldsymbol w\|^2\le(\alpha^2/K_{\mathrm{dr}})\,a_u(\boldsymbol w,\boldsymbol w)\le\vartheta S\,a_u(\boldsymbol w,\boldsymbol w)$. Hence
		\begin{equation*}
			\left(S+2c_0+\frac{2\Delta t\,\kappa_0}{C_\Omega^2}\right)\|e\|^2
			\le S\|e'\|^2-(2-\vartheta)a_u(\boldsymbol w,\boldsymbol w).
		\end{equation*}
		Taking $\vartheta=2$ proves~\eqref{eq:fixed_stress_contraction_basic}. For the sharper estimate, \eqref{eq:proof_mech} shows that $\boldsymbol w$ represents $\boldsymbol v_h\mapsto\alpha(e',\nabla\!\cdot\boldsymbol v_h)_\Omega$ in the $a_u$ inner product, so~\eqref{eq:divergence_lifting} gives $a_u(\boldsymbol w,\boldsymbol w)\ge\alpha^2\beta_{\mathrm{div}}^{-1}\|e'\|^2$. Combining,
		\begin{equation*}
			\left(S+2c_0+\frac{2\Delta t\,\kappa_0}{C_\Omega^2}\right)\|e\|^2\le\left(S-\frac{(2-\vartheta)\alpha^2}{\beta_{\mathrm{div}}}\right)\|e'\|^2.
		\end{equation*}
		With $\gamma_1=(2-\vartheta)\alpha^2/\beta_{\mathrm{div}}$ and $\gamma_2=2c_0+2\Delta t\,\kappa_0/C_\Omega^2$, the inequality $(S-\gamma_1)(S+\gamma_1+\gamma_2)\le S(S+\gamma_2)$ yields~\eqref{eq:fixed_stress_contraction}.
	\end{proof}

	The physical, minimal sufficient, and optimal values of $S$ generally differ~\cite{storvik2019optimization}.
	\endgroup
\end{revision}

\section{Mandel reference solution}
\label{app:mandel_reference}
\begin{revision}
	\begingroup
	Let $k_{\mathrm{perm}}$ be the intrinsic permeability, $\mu_f$ the fluid viscosity, and $\sigma_0$ the magnitude of the reference compressive stress. Then $\kappa=k_{\mathrm{perm}}/\mu_f$, $\mu=E/[2(1+\nu)]$, and $K_{\mathrm{dr}}=E/[3(1-2\nu)]$. For this benchmark, $\alpha=1$. Define the undrained bulk modulus $K_u=K_{\mathrm{dr}}+\alpha^2M$, Skempton coefficient $B_s=\alpha M/K_u$, undrained Poisson ratio $\nu_u$, and consolidation diffusivity $c_v$ by
	\begin{equation}
		\nu_u=\frac{3\nu+\alpha B_s(1-2\nu)}{3-\alpha B_s(1-2\nu)},\qquad
		c_v=\frac{2\kappa B_s^2\mu(1-\nu)(1+\nu_u)^2}{9(1-\nu_u)(\nu_u-\nu)}.
	\end{equation}
	For the values in Table~\ref{tab:mandel}, $c_0=1.2005\times10^{-9}$\,Pa$^{-1}$, $\kappa=1.5\times10^{-6}$\,m$^2$/(Pa\,s), and $c_v=1.0088$\,m$^2$/s. Let $\xi_j$, $j=1,2,\ldots$, denote the positive roots of
	\begin{equation}
		\tan\xi_j=\frac{1-\nu}{\nu_u-\nu}\,\xi_j,
	\end{equation}
	and let $N_s=16$ be the number of roots satisfying $\xi_j<50$. Truncating the classical series~\cite{cheng1988direct,ferronato2010fully} after these $N_s$ terms gives the reference profiles
	\begin{subequations}\label{eq:mandel_profiles}
		\begin{align}
			p^{\mathrm{ref}}(x,t)   & =2p_{\mathrm u}\sum_{j=1}^{N_s}\frac{\sin\xi_j}{\xi_j-\sin\xi_j\cos\xi_j}
			\left[\cos\!\left(\frac{\xi_jx}{a}\right)-\cos\xi_j\right]
			\exp\!\left(-\frac{\xi_j^2c_vt}{a^2}\right),                                                        \\
			u_y^{\mathrm{ref}}(y,t) & =\left[-\frac{\sigma_0(1-\nu)}{2\mu}
				+\frac{\sigma_0(1-\nu_u)}{\mu}\sum_{j=1}^{N_s}
				\frac{\sin\xi_j\cos\xi_j}{\xi_j-\sin\xi_j\cos\xi_j}
				\exp\!\left(-\frac{\xi_j^2c_vt}{a^2}\right)\right]y,
		\end{align}
	\end{subequations}
	where $p_{\mathrm u}=B_s(1+\nu_u)\sigma_0/3$ is the analytical pressure immediately after undrained loading. With this stress convention, the force per unit out-of-plane thickness on the full plate is $2a\sigma_0$.
	\endgroup
\end{revision}

\bibliographystyle{unsrtnat}
\setlength{\bibsep}{0pt}
\renewcommand{\bibfont}{\fontsize{8}{8.7}\selectfont}
\bibliography{paper}

\end{document}